\documentclass[11pt]{amsart}
\usepackage{amssymb, amsmath, amsthm}
\usepackage{enumitem}
\usepackage{xcolor}
\usepackage[final]{hyperref}
\hypersetup{colorlinks=true, linkcolor=blue!60!black, citecolor=blue!60!black, urlcolor=blue!60!black,
  pdftitle={Smooth Minkowski flows for torsional rigidity}, pdfauthor={Graziano Crasta, Ilaria Fragal\`a},
  pdfsubject={Worn stones, Gauss curvature flows, torsional rigidity}, pdfkeywords={Worn stones, Gauss curvature flows, torsional rigidity,
  Lp-Minkowski problem, P-function, maximum principle, logarithmic Brunn-Minkowski inequality}, bookmarksnumbered=true}
\usepackage[a4paper, centering]{geometry}
\newtheorem{theorem}{Theorem}
\newtheorem{proposition}[theorem]{Proposition}
\newtheorem{lemma}[theorem]{Lemma}
\theoremstyle{definition}
\newtheorem{definition}[theorem]{Definition}
\theoremstyle{remark}
\newtheorem{remark}[theorem]{Remark}
\numberwithin{equation}{section}
\def\R{\mathbb{R}}
\def\N{\mathbb{N}}
\def\e{\varepsilon}
\def\haus{\mathcal{H}^{n-1}}
\newcommand{\res}{\mathop{\hbox{\vrule height 7pt width .5pt depth 0pt
\vrule height .5pt width 6pt depth 0pt}}\nolimits}
\def\tor{\mathcal{T}}
\newcommand{\fvm}{{\mu}}
\newcommand{\cF}{{\zeta_p}}
\newcommand{\Hs}{{\haus\res\sphere}}
\def\curv{G}
\def\E{\mathcal{E}_p}
\def\S{\mathbb{S}}
\def\sphere{\S^{n-1}}

\def\Xint#1{\mathchoice
{\XXint\displaystyle\textstyle{#1}}
{\XXint\textstyle\scriptstyle{#1}}
{\XXint\scriptstyle\scriptscriptstyle{#1}}
{\XXint\scriptscriptstyle\scriptscriptstyle{#1}}
\!\int}
\def\XXint#1#2#3{{\setbox0=\hbox{$#1{#2#3}{\int}$ }
\vcenter{\hbox{$#2#3$ }}\kern-.6\wd0}}
\def\dashint{\Xint-}
\def\Sint{\dashint_{\sphere}}

\DeclareMathOperator{\diam}{diam}
\DeclareMathOperator{\trace}{tr}
\DeclareMathOperator{\dist}{dist}
\DeclareMathOperator{\sgrad}{\nabla_{\S^{n-1}}}

\begin{document}

\title{Smooth Minkowski flows for torsional rigidity}

\author[G.~Crasta, I.~Fragal\`a]{Graziano Crasta, Ilaria Fragal\`a}

\address[Graziano Crasta]{Dipartimento di Matematica ``G.\ Castelnuovo'',
Sapienza University of Rome\\
P.le A.\ Moro 5 -- 00185 Roma (Italy)}
\email{graziano.crasta@uniroma1.it}

\address[Ilaria Fragal\`a]{
Dipartimento di Matematica, Politecnico\\
Piazza Leonardo da Vinci, 32 --20133 Milano (Italy)}
\email{ilaria.fragala@polimi.it}



\date{December 23, 2026}

\begin{abstract}
For $p\ge0$, we study the normalized $L_p$-Minkowski flows for torsional rigidity associated with a positive and even weight on the sphere. In particular, the cases $p=1$ and $p=0$ correspond respectively to the Minkowski and to the logarithmic Minkowski problem for torsion, and in the latter case, for a constant weight, the flow is the variational counterpart of Firey's worn-stone flow introduced in our previous work \cite{CF24}. Compared with the classical flows by Gauss curvature, the speed contains an additional nonlocal factor, the inverse square of the boundary gradient of the torsion function, which blows up if corners are formed. We prove that, in any space dimension, starting from an origin-symmetric body with smooth boundary of positive Gauss curvature, the flow has a unique smooth solution, defined for all times. Moreover, this solution converges, smoothly and exponentially fast, to the unique origin-symmetric solution of the corresponding normalized $L_p$-Minkowski problem.
\end{abstract}

\maketitle

\section{Introduction}\label{sec:intro}

In this paper we study a family of geometric-variational flows for convex bodies, whose speed depends on the Gauss curvature of the boundary and on the boundary gradient of the torsion function, and whose stationary shapes are the solutions of the $L_p$-Minkowski problem for torsional rigidity.
They are the natural counterpart, for torsional rigidity, of the classical curvature flows associated with the $L_p$-Minkowski problems for the surface area measure, which we briefly recall below. For a comprehensive account of these problems we refer to the book \cite{BRF24} by B\"or\"oczky, Figalli and Ramos, and for a broad presentation of geometric curvature flows to the treatise \cite{ACGL} by Andrews, Chow, Guenther and Langford.

Given an even and positive function $f\in C^\infty(\sphere)$, the $L_p$-Minkowski problem, introduced by Lutwak \cite{Lut93} for $p>1$ and later considered for all real $p$, consists in finding a convex body $K$, with support function $h_K$ and surface area measure $S_K$, such that
\begin{equation}\label{f:classMink}
h_K^{1-p}\,S_K=f\,\Hs\,.
\end{equation}
For $p=1$ this is the classical Minkowski problem, and for $p=0$ it is the logarithmic Minkowski problem, studied in \cite{BLYZ2}. If the boundary of $K$ is smooth, with positive Gauss curvature, the measure $S_K$ has density $1/\curv_K$, where $\curv_K(x)$ denotes the Gauss curvature of $\partial K$ at the point with outer normal $x\in\sphere$, and \eqref{f:classMink} becomes
\begin{equation}\label{f:classeq}
h_K=f\,h_K^p\,\curv_K\qquad\text{on }\sphere\,.
\end{equation}
This equation has a natural dynamical interpretation: it expresses the balance between an erosion, which moves the boundary inwards with normal speed $f\,h_K^p\,\curv_K$, and a dilation, which moves it outwards with normal speed $h_K$. One is thus led to look for solutions as equilibria of the evolution of convex bodies $\Omega_t$ driven by these two opposite effects:
\begin{equation}\label{f:classflow}
\frac{\partial h}{\partial t}(x,t)=-\zeta(t)\,f(x)\,h(x,t)^p\,\curv(x,t)+h(x,t)\,.
\end{equation}
Here $h(\cdot,t):=h_{\Omega_t}$ and $\curv(\cdot,t):=\curv_{\Omega_t}$ are the support function and the Gauss curvature of $\Omega_t$, and $\zeta(t)>0$ is chosen so as to keep the volume fixed. A body $K$ with smooth boundary of positive Gauss curvature is a stationary point of~\eqref{f:classflow} if and only if it solves~\eqref{f:classMink} with $\zeta f$ in place of $f$, for some constant $\zeta>0$, and except for $p= n$ the constant $\zeta$ can be removed by a dilation of $K$. Thus, up to dilations, the stationary points of~\eqref{f:classflow} are the smooth solutions of the classical $L_p$-Minkowski problem. This approach has been widely used, starting from the work of Chou and Wang \cite{chouwang00} on the case $p=1$, to solve Minkowski-type problems by means of flows by Gauss curvature: see \cite{BIS19} for the $L_p$-Minkowski problem with smooth even data, and \cite{CHZ19,LSW20} for dual Minkowski problems.

In the special case $p=0$ and $f$ constant, \eqref{f:classflow} is the normalized form of the flow by Gauss curvature introduced by Firey  in the seminal paper  \cite{firey},
as a model for worn stones, in which the rate of wear is proportional to the density of contact points with the abrasive plane per unit surface area, namely to the Gauss curvature. Existence of the corresponding flow was proved by Tso \cite{Tso}, and convergence of the normalized flow to round spheres, conjectured by Firey, by Andrews for surfaces \cite{A99} and by Brendle, Choi and Daskalopoulos in every dimension \cite{BCD}; see also \cite{GuanNi,AGN16}.

Thus, classical Minkowski problems and related curvature flows are nowadays equally well understood. The situation is different when the volume is replaced by a variational functional, such as the Newtonian capacity, the first Dirichlet eigenvalue of the Laplacian, or the torsional rigidity:
in this variational setting,  the study of stationary problems has been largely accomplished in the past three decades,
while the corresponding flows still await an adequate investigation, which we aim to undertake in this paper.
Concerning the stationary problems, the $L_p$-Minkowski problem reads
\begin{equation}\label{f:varMink}
h_K^{1-p}\,\fvm_K=f\,\Hs\,.
\end{equation}
Here  $\fvm_K$  is the first variation measure of the functional (which plays the same role as the surface area measure
$S_K$ for volume), namely the push-forward through the Gauss map of the measure $|\nabla u_K|^2\,d\haus$ on $\partial K$, where $u_K$ is the associated state function (respectively, the capacitary potential, the first Dirichlet eigenfunction, or the torsion function). The study of~\eqref{f:varMink}
started with the milestone paper by Jerison \cite{Je96}, who solved the case $p=1$ for the capacity, and then treated the eigenvalue in \cite{Je}. The case $p=1$ was settled for the torsional rigidity by Colesanti and Fimiani \cite{CoFi}, and studied for nonlinear capacities in \cite{CNSXYZ}. As for the other values of $p$, solutions were obtained for the capacity by Zou and Xiong \cite{ZX20} if $p>1$, and for the torsional rigidity by Chen and Dai \cite{CD20} if $p>1$, $p\ne n+2$, and by Hu and Liu \cite{HL21} if $0<p<1$. A presentation of these problems can be found in the monograph \cite[Section~9.5]{BRF24}. The logarithmic case $p=0$ has been understood only recently. For the torsional rigidity and the eigenvalue, the existence of origin-symmetric solutions was proved by Langharst and Ulivelli \cite{LU24} (see also \cite{Hu23} for the torsional rigidity, without symmetry assumptions), and their uniqueness by Liu, Lu and Sun \cite{LLS26}, as a consequence of the logarithmic Brunn--Minkowski inequalities for these functionals, which we proposed in \cite{CF24}; their proof builds on \cite{OAI26}, which deals with the inequality for the volume conjectured in \cite{BLYZ}. For the capacity, origin-symmetric solutions exist, but they are not unique in general \cite{CF26}.

As in the geometric case, evolutionary flows can be naturally associated with the $L_p$-Minkowski problems \eqref{f:varMink}
(in particular, the variational counterparts of Firey's model, corresponding to $p=0$ and $f$ constant, were introduced in \cite{CF24}).
 The questions which arise concerning these flows are again the existence of a solution for all times,
 its regularity properties and convergence to an ultimate shape.
 However, a new difficulty appears here, because the Gauss curvature in~\eqref{f:classflow} is multiplied by $|\nabla u|^{-2}$ evaluated on the boundary of the evolving body, where $u$ is its state function.
Though  flows of this kind have been widely  used in recent literature to solve Minkowski-type problems for the torsional rigidity and similar functionals (see
\cite{Hu24,HLM22,LZ24,SX22,ZZ24,ZZ24b,ZZ25,ZZ25b}),
the proofs of global existence given there are not complete. We refer to \cite[Subsection~1.2]{CF26} for a detailed discussion in this respect.
 The core of the problem is that the factor $|\nabla u| ^ { -2}$ is nonlocal, and it makes the flow uniformly parabolic only as long as $|\nabla u|$ stays bounded between two positive constants on the boundary: since on a convex polytope $\nabla u$ vanishes at the vertices for the torsional rigidity and the eigenvalue, and blows up there for the capacity, such a bound is actually a regularity property, which excludes the formation of corners and cannot be deduced from $C^0$ estimates alone.

For this reason, in \cite{CF26} we considered an implicit time discretization of the flows, which requires no regularity of the evolving bodies: we proved that such a {\it discrete} flow is defined for all times, that its limit points solve the corresponding logarithmic Minkowski problem, and that, for the torsional rigidity and the eigenvalue, the whole discrete flow converges to the unique origin-symmetric solution, in contrast with the case of capacity, where uniqueness may fail.  We did not address the existence of smooth solutions to the {\it continuous} flows.

The present paper is devoted to this question.
We choose to focus on the torsional rigidity, though we believe that a similar approach, with suitable modifications, may apply to other variational functionals.
Moreover, while \cite{CF26} deals with the logarithmic case $p=0$, here we consider the flows associated with the $L_p$-Minkowski problems for every $p\ge0$, and we also determine their asymptotic behaviour.

Recall that the torsional rigidity of a convex body $\Omega$ is given by $\tor(\Omega)=\int_\Omega u_\Omega$, where $u_\Omega$ is the torsion function of $\Omega$, namely the solution of $-\Delta u=1$ in $\Omega$ with $u=0$ on $\partial\Omega$.  The associated flow we consider reads:
\begin{equation}\label{f:flow}
\frac{\partial h}{\partial t}(x,t)=-\cF(h)\,f(x)h(x,t)^p\,\frac{\curv(x,t)}{|\nabla u(\nabla h(x,t),t)|^2}+h(x,t)\,,\quad (x,t)\in\sphere\times(0,T)\,.
\end{equation}
Here $p\ge0$ is fixed,  $h(\cdot,t)$ and $\curv(\cdot,t)$ are defined as in~\eqref{f:classflow}, $u(\cdot,t):=u_{\Omega_t}$ is the torsion function of $\Omega_t$, $\nabla h(x,t)$ is the point of $\partial\Omega_t$ with outer normal $x$ (namely, the gradient at $x$ of the $1$-homogeneous extension of $h(\cdot,t)$ to $\R^n$), and $\cF(h)$ is a normalization factor chosen so as to keep the torsional rigidity along the flow  equal to that of the initial body $\Omega_0$ (see Lemma~\ref{l:basic}):
\begin{equation}\label{f:zeta}
\cF(h):=\frac{(n+2)\,\tor(\Omega_0)}{\int_{\sphere}fh^p}\,.
\end{equation}

In particular, for $p=0$, \eqref{f:flow} is the flow whose discrete version we considered in \cite{CF26}, which was introduced in \cite{CF24} for $f$ constant, while for $p=1$ it is the flow considered by Hu \cite{Hu24}.

By analogy with~\eqref{f:classeq}, a stationary shape $K$ of~\eqref{f:flow} satisfies
\begin{equation}\label{f:eq}
h_K^{1-p}\,\frac{|\nabla u_K(\nabla h_K)|^2}{\curv_K}=\cF(h_K)\,f\qquad\text{on }\sphere\,,
\end{equation}
where $u_K$ is the torsion function of the interior of $K$; if $f$ is constant, a direct computation shows that~\eqref{f:eq} is solved by the ball centred at the origin with torsional rigidity $\tor(\Omega_0)$. Equation~\eqref{f:eq} is the smooth form of the normalized $L_p$-Minkowski problem for torsion,
\begin{equation}\label{f:weq}
h_K^{1-p}\,\fvm_K=\cF(h_K)\,f\,\Hs\,,
\end{equation}
where $\fvm_K$ is the first variation measure of $\tor$ at $K$, which is defined for every convex body \cite{CoFi}.  As in the classical case, with $n+2$ in place of $n$, for $p\ne n+2$ a dilation of $K$ transforms~\eqref{f:weq} into~\eqref{f:varMink}, while for $p=n+2$ the left-hand side is invariant under dilations, and the scale is fixed by the factor $\cF(h_K)$.

We remark that the flow~\eqref{f:flow} has a variational structure. Setting
\begin{equation}\label{f:entropy}
\E(\Omega):=\Sint f\,e_p(h_\Omega)\,,\qquad e_p(r):=\begin{cases}(r^p-1)/p &\text{if }p>0,\\ \log r&\text{if }p=0,\end{cases}
\end{equation}
for every $p\ge0$, \eqref{f:flow} is the gradient flow of $\E$ on the level set $\{\tor=\tor(\Omega_0)\}$, with respect to the metric described in \cite[Proposition~9]{CF26}, in which the normalization constant is replaced by $\cF(h)$: the proof given there for $p=0$ applies with $f$ replaced by $fh^p$. In particular, $\E$ is non-increasing along the flow.

\smallskip
We can now state our first  main result (for the notion of smooth solution, see Definition~\ref{d:solution}).
\begin{theorem}\label{t:global}
Let $n\ge2$ and $p\ge0$, let $f\in C^\infty(\sphere)$ be even and positive, and let $\Omega_0$ be an origin-symmetric convex body with smooth boundary of positive Gauss curvature.
 Then the flow~\eqref{f:flow}  with initial body $\Omega_0$ has a unique smooth solution on $[0,+\infty)$.
\end{theorem}

Let us outline the proof of Theorem~\ref{t:global}. Local existence and uniqueness, which hold without any symmetry assumption, follow from Lunardi's theory of fully nonlinear parabolic equations \cite{Lun95}: in spite of the nonlocal term, this theory applies because the differential of the map $h\mapsto|\nabla u_h(\nabla h)|^2$ is an operator of lower order. This is done in Section~\ref{sec:local} (Lemma~\ref{l:areg} and Theorem~\ref{t:short}), where the same theory also provides a continuation criterion, which reduces global existence to a priori estimates on bounded time intervals: a $C^{2,\gamma}$ bound for $h$, and positive lower bounds for $h$ and for the principal radii. The bounds for $h$, namely $B_\delta(0)\subset\Omega_t\subset B_D(0)$, follow from the monotonicity of the entropy~\eqref{f:entropy} and the conservation of the torsional rigidity along the flow, and it is here that the symmetry of $\Omega_0$ is needed (Lemma~\ref{l:basic}(ii) in Section~\ref{sec:prel}). The curvature estimates are obtained in three steps, carried out in Sections~\ref{sec:P}--\ref{sec:cont}.

First, instead of looking for a direct lower bound for $|\nabla u|$, we estimate the \emph{abrasion speed}
\begin{equation}\label{f:sigma-def}
\sigma:=h-\partial_th\,,
\end{equation}
namely the contribution to the normal velocity due to erosion, taken with positive sign. We prove that $\sigma$ is bounded between two positive constants, uniformly in time (Theorem~\ref{t:speed}(i)--(ii), proved in Section~\ref{sec:speed}), by applying the maximum principle to $\sigma/(h-\e)$, as in Tso's estimate \cite{Tso}, and to $\sigma h^m$, with $m$ large. Compared with the classical case, the evolution equation of $\sigma$ contains an additional nonlocal term, namely the time derivative of $\log|\nabla u(\nabla h(x,t),t)|^2$. We control it, without any a priori lower bound for $|\nabla u|$, by comparing the shape derivative of $u$, which is a harmonic function, with suitable harmonic and subharmonic functions. These are constructed from the harmonic function generated by dilations and from the square root of the classical $P$-function of Payne, $P:=|\nabla u|^2+\frac2n\,u$. The function $\sqrt P$, which coincides with $|\nabla u|$ on the boundary, is subharmonic (Theorem~\ref{t:P}, proved in Section~\ref{sec:P}). As a by-product, we obtain a boundary inequality (see~\eqref{f:Xi}) involving the mean curvature and the normal derivative of the harmonic extension of $|\nabla u|$, valid on every smooth bounded domain, with equality only for balls, which may be of independent interest.

Second, the bounds for $\sigma$ exclude the formation of corners. Indeed, by~\eqref{f:flow}, the first variation measure of $\Omega_t$ is $\fvm_{\Omega_t}=(\cF fh^p/\sigma)\,\Hs$, so that at each time $\Omega_t$ solves a Minkowski problem for torsion, with a density bounded between two positive constants. The regularity theory of \cite[Section~6]{CF26} then shows that $\partial\Omega_t$ is strictly convex and of class $C^{1,\beta}$, and that $|\nabla u|$ is bounded away from zero on $\partial\Omega_t$, with estimates independent of $t$ (Theorem~\ref{t:speed}(iii)--(iv)).

Third, we exclude flattening, which is the content of Section~\ref{sec:cont}. The previous steps give two-sided bounds for the Gauss curvature, which control the product of the principal radii but, except in the plane, not each of them. After a change of time and a localization, the support function, written in local coordinates as a function $v(y,s)$ convex in the space variables (see Lemma~\ref{l:sections}), solves the parabolic Monge--Amp\`ere equation of Krylov \cite{Kry76},
\[
-v_s\det D^2_y v=F,
\]
with $F$ bounded between two positive constants and H\"older continuous (Lemma~\ref{l:holder}). The available regularity results do not apply directly to this case: the interior estimates of Wang--Wang \cite{WW92CFflow} require a Lipschitz right-hand side, and the $L^q$ estimates in \cite{GH01CFflow,Tang13} require integrability assumptions on its time derivative. We obtain the upper bound for the principal radii (Proposition~\ref{p:bounded-radii}) by combining the approximation by solutions with constant right-hand side, due to Guti\'errez--Huang \cite{GH98CFflow,GH01CFflow}, with an iteration on sections of decreasing height, as in the elliptic theory (cf.~\cite{JW07,LWMA}); the details are given in Appendix~\ref{app:radii}. The lower bound then follows from the bound for the Gauss curvature, and the estimates for uniformly parabolic equations yield continuation (Proposition~\ref{p:radii}), which completes the proof of Theorem~\ref{t:global}.

\smallskip
Our second result concerns the asymptotic behaviour of the flow.

\begin{theorem}\label{t:asym}
Under the same assumptions as in Theorem~\ref{t:global}, denoting by $h$ the solution of~\eqref{f:flow}, we have:
\begin{itemize}[leftmargin=*]
\item[(i)] as $t\to+\infty$, $h(\cdot,t)$ converges to $h_K$ in $C^\infty(\sphere)$,
where $K$ is the unique origin-symmetric solution of~\eqref{f:weq}. The body $K$ is smooth, with positive Gauss curvature, and it is the unique minimizer of~\eqref{f:entropy} among origin-symmetric bodies of torsion $\tor(\Omega_0)$;
\item[(ii)] the convergence is exponential: there exists $\omega_0>p$ such that, for every $\omega\in(0,\omega_0)$ and $k\in\N$,
\[
\|h(\cdot,t)-h_K\|_{C^k(\sphere)}\le C\,e^{-\omega t}\qquad\text{for every }t\ge0\,,
\]
where the constant $C>0$ depends on $\omega$, $k$ and $h$.
\end{itemize}
\end{theorem}

\smallskip
The convergence in Theorem~\ref{t:asym}(i) relies on the Brunn--Minkowski inequality for torsion: the classical one for $p\ge1$, and the logarithmic one, recently proved in \cite{LLS26} building on \cite{OAI26}, for $0\le p<1$ (see also the lecture notes \cite{Liv26}). Indeed, these inequalities imply that every origin-symmetric solution of~\eqref{f:weq} is the unique minimizer of the entropy $\E$ among origin-symmetric bodies with the same torsion (Lemma~\ref{l:minE}). On the other hand, since the bounds for the abrasion speed are uniform in time, so are all the estimates in the proof of Theorem~\ref{t:global}, and the trajectory $\{h(\cdot,t)\}_{t\ge0}$ is relatively compact in $C^\infty(\sphere)$. The dissipation of $\E$ shows that at least one limit point solves~\eqref{f:weq}, and, since $\E$ takes the same value at all the limit points, they all coincide with it.

The exponential rate in (ii) is instead governed by the linearization of the flow at $K$. The infinitesimal form of the logarithmic Brunn--Minkowski inequality only gives a non-strict bound for the corresponding quadratic form. For $p>0$ this bound already implies exponential convergence with any rate $\omega<p$, while for $p=0$ it gives no rate. To obtain $\omega_0>p$, we have to show that the bound is strict (Lemma~\ref{l:gap}). This does not follow from the characterization of the equality cases, since a strictly concave function may have vanishing second derivative at a point. In Appendix~\ref{app:gap} we prove it by exploiting the validity of the logarithmic inequality at all smooth bodies close to $K$: we first obtain the strict inequality for the volume, and then we transfer it to torsion by means of the heat content, see Lemmas~\ref{l:vol} and~\ref{l:tor}. The strict inequality for the volume is equivalent to a strict spectral inequality for the Hilbert--Brunn--Minkowski operator, conjectured by Milman \cite[Section~1.2]{Mil25}. The fact that it follows from the validity of the non-strict inequality for all bodies was already proved by He and Liu \cite{HL25} and by Wang \cite{Wan25}, see Remark~\ref{r:HBM}.

Let us comment on the role of the logarithmic inequality \cite{OAI26,LLS26} in our results. Theorem~\ref{t:global} does not use it, nor does Theorem~\ref{t:asym}(i) for $p\ge1$. It is used in Theorem~\ref{t:asym}(i) for $0\le p<1$ and, for every $p\ge0$, in the proof that $\omega_0>p$. For $p>1$, the classical inequality already gives exponential convergence with any rate $\omega<p-1$ (Remark~\ref{r:classical}). If $f$ is constant, the strict inequality for the linearization is elementary, and for $p=0$ the whole of Theorem~\ref{t:asym} is independent of the logarithmic inequality (see the end of Section~\ref{sec:conv}).

\smallskip
\textbf{Outline of the paper.} Section~\ref{sec:prel} contains some preliminaries, and Section~\ref{sec:local} local existence and the continuation criterion. Sections~\ref{sec:P} and~\ref{sec:speed} are devoted to the subharmonicity of $\sqrt P$ and to the bounds for the abrasion speed, respectively. Theorem~\ref{t:global} is proved in Section~\ref{sec:cont}, and Theorem~\ref{t:asym} in Section~\ref{sec:conv}. Appendices~\ref{app:radii} and~\ref{app:gap} contain the proofs of the principal radius bound (Proposition~\ref{p:bounded-radii}) and of the strict infinitesimal inequality (Lemma~\ref{l:gap}), respectively.

\section{Preliminaries}\label{sec:prel}

Throughout the paper, unless otherwise stated, $n\ge2$, $p\ge0$ is fixed, and $f\in C^\infty(\sphere)$ is even and positive. For a function $\varphi$ on $\sphere$ we denote by
$\sgrad\varphi$ its gradient, and by $\nabla_i\varphi$, $\nabla_{ij}\varphi,\dots$ its covariant derivatives in a local orthonormal frame of the
standard metric. If $h$ is the support function of a convex body with smooth boundary of positive Gauss curvature, the matrix $W=(w_{ij})$,
$w_{ij}:=\nabla_{ij}h+h\,\delta_{ij}$, is positive definite, and its eigenvalues are the principal radii of $\partial\Omega$ at the point
$\nabla h(x)=\sgrad h(x)+h(x)\,x$. The map $x\mapsto\nabla h(x)$ is the inverse of the Gauss map, and its differential is $W$, once $T_x\sphere$ and
$T_{\nabla h(x)}\partial\Omega$ are both identified with $x^\perp$. We write $(w^{ij}):=W^{-1}$,
\[
\curv:=(\det W)^{-1}\,,\qquad H:=\trace W^{-1}=w^{ii}\,,
\]
so that $\curv$ is the Gauss curvature and $H$ is the sum of the principal curvatures; repeated indices are summed. On $\partial\Omega$, $\nu$ is the outer
unit normal, $X$ is the position vector, and $u_{\nu\nu}:=\nabla^2u(\nu,\nu)$.

\begin{definition}\label{d:solution}
Let $\Omega_0$ be a convex body containing the origin in its interior, with smooth boundary of positive Gauss curvature. A \emph{smooth solution} of~\eqref{f:flow}
on $[0,T)$ is a function $h\in C^\infty(\sphere\times[0,T))$ such that, for every $t$, $h(\cdot,t)$ is the support function of a convex body
$\overline{\Omega_t}$ containing the origin in its interior, with smooth boundary of positive Gauss curvature, $h(\cdot,0)=h_{\Omega_0}$, and~\eqref{f:flow} holds with $\cF$ given
by~\eqref{f:zeta}.
\end{definition}

 Along a smooth solution we write $u_t=u(\cdot,t)$ for the torsion function of $\Omega_t$, and
\[
a(x,t):=|\nabla u_t(\nabla h(x,t))|^2\,,\qquad \rho:=\frac a\curv\,,
\]
and we recall that $\sigma=h-\partial_th$ is the abrasion speed~\eqref{f:sigma-def}. Then $\fvm_{\Omega_t}=\rho\,\Hs$, and~\eqref{f:flow} reads
\begin{equation}\label{f:sigma}
\sigma=\frac{\cF fh^p\curv}{a}=\frac{\cF fh^p}{\rho}\,.
\end{equation}
By Hopf's lemma, $a>0$, and hence $\sigma>0$.

\begin{lemma}\label{l:basic}
Let $h$ be a smooth solution of~\eqref{f:flow} on $[0,T)$.
\begin{itemize}
\item[(i)] $\tor(\Omega_t)=\tor(\Omega_0)$ for every $t$, and
\begin{equation}\label{f:dissip}
\frac{d}{dt}\E(\Omega_t)=-\frac1\cF\Sint\frac{(\cF fh^p-h\rho)^2}{h\rho}\le0\,.
\end{equation}
\item[(ii)] If every $\Omega_t$ is origin-symmetric, there exist $0<\delta<D$, depending only on $n$, $p$, $f$, $\tor(\Omega_0)$ and $\E(\Omega_0)$, such that
$B_\delta(0)\subset\Omega_t\subset B_D(0)$ for every $t$. Moreover $|\nabla u_t|\le D$ in $\Omega_t$, and $\cF$ is bounded between two positive constants depending on the same data.
\end{itemize}
\end{lemma}

\begin{proof}
(i) We have $\int_{\sphere}h\,d\fvm_\Omega=(n+2)\tor(\Omega)$, and $\frac{d}{dt}\tor(\Omega_t)=\int_{\sphere}\partial_th\,d\fvm_{\Omega_t}$ \cite[Theorem~3.1, Corollary~3.2 and Theorem~4.1]{CoFi}.
Hence, by~\eqref{f:sigma}, $\frac{d}{dt}\tor(\Omega_t)=(n+2)\tor(\Omega_t)-\cF\int_{\sphere}fh^p=(n+2)\big(\tor(\Omega_t)-\tor(\Omega_0)\big)$, so that $\tor(\Omega_t)=\tor(\Omega_0)$.
Then $\Sint h\rho=\cF\Sint fh^p$, and
\[
\frac{d}{dt}\E(\Omega_t)=\Sint fh^p-\Sint\frac{\cF f^2h^{2p}}{h\rho}=-\frac1\cF\Sint\frac{(\cF fh^p-h\rho)^2}{h\rho}\,.
\]
(ii) Since $e_p(r)\ge\log r$ for $p\ge0$, the logarithmic entropy $\Sint f\log h$ is bounded from above by $\E(\Omega_t)\le\E(\Omega_0)$. The inclusions follow from the $C^0$ estimates for origin-symmetric bodies in \cite[Proposition~11]{CF26}, and the gradient bound
$|\nabla u_t|\le\frac12\diam(\Omega_t)$ is proved in \cite[Lemma~2.3]{CoFi} (where the torsion function is normalized by $\Delta u=-2$), see also
\cite[Proposition~7(i)]{CF26}. The bounds for $\cF$ follow from~\eqref{f:zeta} and $\delta\le h\le D$.
\end{proof}

For the proof of Theorem~\ref{t:speed} we shall need the following formulas for the shape derivatives of the torsion function.

\begin{lemma}\label{l:shape}
Let $h$ be a smooth solution of~\eqref{f:flow} on $[0,T)$, let $t\in[0,T)$, and write $\Omega=\Omega_t$, $u=u_t$.
\begin{itemize}
\item[(i)] The function $\dot u:=\partial_tu(\cdot,t)$ is harmonic in $\Omega$ and smooth up to $\partial\Omega$, and
$\dot u(\nabla h(x,t))=a(x,t)^{1/2}\,\partial_th(x,t)$ for $x\in\sphere$.
\item[(ii)] For $x\in\sphere$ and $z:=\nabla h(x,t)$, we have $\partial_t\nabla h(x,t)=\sgrad\partial_th(x,t)+\partial_th(x,t)\,x$ and
\[
\partial_t\big(a^{1/2}\big)(x,t)=-\nabla^2u(z)\big[\nu(z),\partial_t\nabla h(x,t)\big]-\partial_\nu\dot u(z)\,.
\]
\item[(iii)] The function $\Psi:=2u-X\cdot\nabla u$ is harmonic in $\Omega$, and on $\partial\Omega$
\[
\Psi=|\nabla u|\,X\cdot\nu\,,\qquad\nabla^2u(\nu,X)+\partial_\nu\Psi=-|\nabla u|\,.
\]
In particular, $\Psi(\nabla h(x,t))=a(x,t)^{1/2}\,h(x,t)$ for $x\in\sphere$.
\item[(iv)] On $\partial\Omega$, $u_{\nu\nu}=-1+H|\nabla u|$.
\end{itemize}
\end{lemma}

\begin{proof}
(i) The torsion function depends smoothly on $t$, up to the boundary (see \cite[Chapter~5]{HP18}), and $\Delta\dot u=\partial_t\Delta u=0$.
Differentiating $u(\nabla h(x,t),t)=0$ in $t$ we get $\dot u=-\nabla u\cdot\partial_t\nabla h$ at $\nabla h(x,t)$, and the claim follows from
$\nabla u=-|\nabla u|\,x$ and $x\cdot\partial_t\nabla h=\partial_th$ there.

(ii) The first identity follows from $\nabla h=\sgrad h+h\,x$. For the second one, differentiate $a^{1/2}(x,t)=-\nabla u(\nabla h(x,t),t)\cdot x$.

(iii) Since $\Delta(X\cdot\nabla u)=2\Delta u+X\cdot\nabla\Delta u=-2$, $\Psi$ is harmonic. On $\partial\Omega$, $u=0$ and $\nabla u=-|\nabla u|\nu$, so that
$\Psi=|\nabla u|\,X\cdot\nu$, and $\partial_\nu\Psi=2u_\nu-u_\nu-\nabla^2u(\nu,X)=-|\nabla u|-\nabla^2u(\nu,X)$.

(iv) On $\partial\Omega$ we have $\Delta u=u_{\nu\nu}+H\,\partial_\nu u$, since $u$ vanishes there.
\end{proof}

\section{Local existence and continuation}\label{sec:local}

We establish here local existence and uniqueness of smooth solutions of~\eqref{f:flow}, and a criterion for their continuation.

\begin{theorem}\label{t:short}\leavevmode
\begin{itemize}
\item[(i)] Let $\Omega_0$ be a convex body containing the origin in its interior, with smooth boundary of positive Gauss curvature. Then~\eqref{f:flow} has a unique smooth solution on $[0,T)$ for some $T>0$. If $\Omega_0$ is origin-symmetric, then so is $\Omega_t$ for every $t$ in the interval of existence.
\item[(ii)] Let $h$ be a smooth solution on $[0,T)$ with $T<+\infty$. If for some $\gamma\in(0,1)$ and $c>0$
\[
\sup_{t\in[0,T)}\|h(\cdot,t)\|_{C^{2,\gamma}(\sphere)}<+\infty\,,\qquad W\ge c\,I\,,\quad h\ge c\quad\text{on }\sphere\times[0,T)\,,
\]
then $h$ extends to a smooth solution on $[0,T+\e)$ for some $\e>0$.
\end{itemize}
\end{theorem}

To apply Lunardi's theory for fully nonlinear parabolic equations we need to know that the boundary gradient of the torsion function depends smoothly on the support function, and that the differential of this map is an operator of lower order.
Let $\alpha\in(0,1)$. For any $k\in\N$ we define the open set
\[
\mathcal U_k:=\big\{h\in C^{k+2,\alpha}(\sphere)\ :\ W(h)>0\big\}\,.
\]

\begin{lemma}\label{l:areg}
Let $\alpha\in(0,1)$ and $k\in\N$. For $h\in\mathcal U_k$, let $u_h$ be the
torsion function of the body $\Omega_h$ with support function $h$, and let $a(h):=|\nabla u_h(\nabla h)|^2$.
Then:
\begin{itemize}
\item[(i)] $a(h)\in C^{k+1,\alpha}(\sphere)$ and $a(h)>0$.
\item[(ii)] The map $h\mapsto a(h)$ is analytic from $\mathcal U_k$ to $C^{k,\alpha}(\sphere)$.
\item[(iii)] For $h\in\mathcal U_k$ and $\varphi\in C^{k+2,\alpha}(\sphere)$, the differential of $a$ satisfies
\[
\|a'(h)\varphi\|_{C^{j,\alpha}(\sphere)}\le C\|\varphi\|_{C^{j+1,\alpha}(\sphere)}\qquad(0\le j\le k),
\]
for a constant $C$ depending on $h$, $j$ and $\alpha$.
\end{itemize}
\end{lemma}

By (i), the target space in (ii) is not optimal, but it suffices here.

\begin{proof}
(i) The map $\nabla h\in C^{k+1,\alpha}(\sphere;\R^n)$ is the inverse of the Gauss map of $\partial\Omega_h$, and its tangential differential $W(h)$ is invertible.
Thus the boundary is locally a graph of class $C^{k+1,\alpha}$, and its Gauss map is of the same class. Since the gradient of a graph function is given by the ratios of the components of its unit normal, the graph is actually of class $C^{k+2,\alpha}$. Hence $u_h\in C^{k+2,\alpha}(\overline{\Omega_h})$ by the Schauder estimates \cite[Theorem~6.19]{GT}. Thus
$a(h)\in C^{k+1,\alpha}(\sphere)$, and $a(h)>0$ by Hopf's lemma.

(ii) Fix $h_0\in\mathcal U_k$. Since $a(h+v\cdot x)=a(h)$ for $v\in\R^n$ (this corresponds to a translation of $\Omega_h$), we may assume that $B_{2c}(0)\subset\Omega_{h_0}$
for some $c>0$, so that $h>c$ for $h$ in a neighbourhood $V$ of $h_0$ in $\mathcal U_k$. Let $\chi\in C^\infty([0,1])$ be nondecreasing, with $\chi=0$ on $[0,\frac14]$ and
$\chi=1$ on $[\frac12,1]$. For $h\in V$, $r\in[0,1]$ and $x\in\sphere$ let
\[
H_r:=(1-\chi(r))\,c+\chi(r)\,h\,,\qquad \Psi_h(rx):=r\,\nabla H_r(x)\,.
\]
$H_r$ is the support function of $K_r:=(1-\chi(r))\,cB_1+\chi(r)\,\Omega_h$; since $cB_1\subset\Omega_h$, the sets $K_r$ are nondecreasing in $r$ and contain $cB_1$,
so that the hypersurfaces $\partial(rK_r)$, $0<r\le1$, are pairwise disjoint, and $\Psi_h$ is a bijection of $\overline{B_1}$ onto $\overline{\Omega_h}$. Moreover
$\Psi_h(y)=cy$ for $|y|\le\frac14$, $x\cdot\partial_r\Psi_h(rx)=H_r(x)+r\chi'(r)(h(x)-c)>0$, and $D\Psi_h(rx)$ maps $T_x\sphere$ onto itself by
$W(H_r)(x)>0$. Hence $\Psi_h$ is a $C^{k+1,\alpha}$ diffeomorphism of $\overline{B_1}$ onto $\overline{\Omega_h}$, and $h\mapsto\Psi_h$ is affine and continuous
from $C^{k+2,\alpha}(\sphere)$ to $C^{k+1,\alpha}(\overline{B_1};\R^n)$. The function $v_h:=u_h\circ\Psi_h$ solves $-\mathrm{div}(M_h\nabla v_h)=J_h$ in $B_1$, $v_h=0$ on
$\sphere$, with $J_h:=\det D\Psi_h$ and $M_h:=J_h(D\Psi_h)^{-1}(D\Psi_h)^{-T}$ analytic functions of $h$ with values in $C^{k,\alpha}(\overline{B_1})$, and
$M_h\ge c_1I$. To apply the Schauder theory in divergence form, we write $J_h=\mathrm{div}\,F_h$, where
\[
F_h(y):=y\int_0^1 t^{n-1}J_h(ty)\,dt\,.
\]
The map $J_h\mapsto F_h$ is linear and continuous in $C^{k,\alpha}$, and the identity holds in the sense of distributions.
By weak solvability and the Schauder estimates \cite[Theorems~8.33 and~8.34]{GT} (with the usual higher order regularity for $k\ge1$), the solution operator $S_0$ of
$-\mathrm{div}(M_{h_0}\nabla v)=\mathrm{div}\,F$ with zero boundary data is bounded from $C^{k,\alpha}$ to $C^{k+1,\alpha}$.
Since
\[
v_h=S_0\big(F_h+(M_h-M_{h_0})\nabla v_h\big)\,,
\]
a Neumann series in $C^{k+1,\alpha}$ gives the analytic dependence of $v_h$ on $h$ near $h_0$. Finally, (ii) follows from the identity
$a(h)=|(D\Psi_h)^{-T}\nabla v_h|^2$ on $\sphere$.

(iii) By Hadamard's formula \cite[Chapter~5]{HP18}, in the form of Lemma~\ref{l:shape}(i)--(ii) with $\partial_t h$ replaced by $\varphi$, we have
\begin{equation}\label{f:da}
a'(h)\varphi=2a(h)^{1/2}\Big(-\nabla^2u_h(\nabla h)\big[x,\sgrad\varphi+\varphi x\big]-\partial_\nu\dot u(\nabla h)\Big)\,,
\end{equation}
where $\dot u$ is harmonic in $\Omega_h$ and $\dot u(\nabla h)=a(h)^{1/2}\varphi$ on $\sphere$.
At this regularity these formulas are justified by differentiating the pullback in (ii), along $h+\varepsilon\varphi$. The Eulerian derivative
$\dot u=(\dot v-(\nabla u_h\circ\Psi_h)\cdot\dot\Psi)\circ\Psi_h^{-1}$ is harmonic, being the locally uniform limit of the harmonic difference quotients of the torsion functions on compact subsets of $\Omega_h$. Its boundary values follow from $\dot v=0$ on $\sphere$ and $\nabla u_h(\nabla h)=-a(h)^{1/2}x$. The formula for $a'(h)$ follows by differentiating the identity $\nabla u_h\circ\Psi_h=(D\Psi_h)^{-T}\nabla v_h$ on $\sphere$.
By (i), $\nabla^2u_h(\nabla h)\in C^{k,\alpha}(\sphere)$; moreover, for $0\le j\le k$, the boundary datum of $\dot u$ has $C^{j+1,\alpha}(\partial\Omega_h)$ norm bounded by $C\|\varphi\|_{C^{j+1,\alpha}(\sphere)}$, since the Gauss map is of class $C^{k+1,\alpha}$.
The boundary Schauder estimates \cite[Theorems~6.19, 8.33 and~8.34]{GT} give the same bound for $\|\dot u\|_{C^{j+1,\alpha}(\overline{\Omega_h})}$, and the claim follows. The same formula defines a bounded extension of $a'(h)$ to $C^{j+1,\alpha}(\sphere)$.
\end{proof}

\begin{proof}[Proof of Theorem~\ref{t:short}]
We use the theory of fully nonlinear parabolic equations in Banach spaces (see \cite[Chapter~8]{Lun95}). For the sake of completeness we give the details needed in our nonlocal setting.

\emph{(i) Local existence and uniqueness.} Fix $\alpha\in(0,1)$, with $\alpha<\gamma$ for the continuation statement, and let $\mathcal U$ be the open set of $h\in C^{2,\alpha}(\sphere)$ with $W(h)>0$ and $h>0$.
By Lemma~\ref{l:areg} with $k=0$, for $h\in\mathcal U\subset\mathcal U_0$ we have $a(h)\in C^{1,\alpha}(\sphere)$, the map $h\mapsto a(h)$ is analytic from $\mathcal U$ to
$C^\alpha(\sphere)$, and $\|a'(h)\varphi\|_{C^\alpha}\le C\|\varphi\|_{C^{1,\alpha}}$.
Equation~\eqref{f:flow} reads $\partial_th=\Phi(h):=h-\cF(h)fh^p/(a(h)\det W(h))$. Both $h\mapsto h^p$ and $h\mapsto\cF(h)$ are analytic on $\mathcal U$. Writing $\sigma=h-\Phi(h)$, the differential is given by
\begin{equation}\label{f:dPhi}
\Phi'(h)\varphi=\varphi+\sigma\trace(W^{-1}W(\varphi))+\frac{\sigma}{a}a'(h)\varphi
-p\frac{\sigma}{h}\varphi+\frac{p\sigma}{\int_{\sphere}fh^p}\int_{\sphere}fh^{p-1}\varphi\,.
\end{equation}
The last two terms are of order zero, so that the differential at $h\in\mathcal U$ is a uniformly elliptic second order operator $P_h$ plus an operator $B_h$ of lower order, which is bounded from $C^{1,\alpha}$ to $C^\alpha$. On ${\mathcal X}:=C^\alpha(\sphere)$, with domain
${\mathcal D}:=C^{2,\alpha}(\sphere)$, $P_h$ is sectorial in the sense of
\cite[Definition~2.0.1]{Lun95}, by localization in smooth charts
and the elliptic generation theorem
\cite[Theorem~3.1.14 and Corollary~3.1.16]{Lun95};
its graph norm is equivalent to the norm of ${\mathcal D}$ by the elliptic Schauder estimate. The interpolation inequality
$\|\varphi\|_{C^{1,\alpha}}\le C\|\varphi\|_{\mathcal X}^{1/2}\|\varphi\|_{\mathcal D}^{1/2}$ shows that $C^{1,\alpha}(\sphere)$ belongs to the class $J_{1/2}$ between ${\mathcal X}$ and ${\mathcal D}$ (see \cite[Definition~1.1.1]{Lun95}), also when ${\mathcal D}$ is endowed with the equivalent graph norm of $P_h$.
Hence, by \cite[Proposition~2.4.1(i)]{Lun95}, $\Phi'(h)=P_h+B_h$ is sectorial with domain ${\mathcal D}$; since $B_h$ has relative bound zero, its graph norm is equivalent to the norm of ${\mathcal D}$.
Thus assumption (8.0.3) in \cite{Lun95} is satisfied. Moreover, $\Phi:\mathcal U\to {\mathcal X}$ is analytic, so that its differential is locally Lipschitz continuous; since the equation is autonomous, assumption (8.1.1) in \cite{Lun95} is satisfied as well.

The closure of ${\mathcal D}$ in ${\mathcal X}$ is the little H\"older space $h^\alpha(\sphere)$, which contains $C^{\gamma'}(\sphere)$ for every $\gamma'>\alpha$. Hence the
compatibility condition $\Phi(\bar u)\in\overline {\mathcal D}$ of \cite[Theorem~8.1.1]{Lun95} holds for every $\bar u\in\mathcal U\cap C^{2,\gamma'}(\sphere)$, $\gamma'>\alpha$,
since then $\Phi(\bar u)\in C^{\gamma'}(\sphere)$. For such $\bar u$, \cite[Theorem~8.1.1]{Lun95} gives $r,\tau_0>0$ such that, for every $t_0$ and every
$x_0\in\mathcal U$ with $\Phi(x_0)\in\overline {\mathcal D}$ and $\|x_0-\bar u\|_{\mathcal D}\le r$, the problem $\partial_th=\Phi(h)$, $h(t_0)=x_0$, has a solution in
$C([t_0,t_0+\tau_0];{\mathcal D})\cap C^1([t_0,t_0+\tau_0];{\mathcal X})$, which is unique in a class containing the smooth solutions. With $\bar u=x_0=h_{\Omega_0}$, this gives
local existence and uniqueness.

\emph{-- Smoothness.} For smooth initial data, spatial and temporal smoothness at positive times can be deduced without differentiating the nonlocal term in local coordinates, by exploiting rotation invariance.
For $R$ in a neighbourhood of the identity in $SO(n)$, put $f_R(x):=f(Rx)$ and $x_R(x):=x_0(Rx)$, and consider the field
\[
\Phi_R(v)=v-\frac{(n+2)\tor(\Omega_0)}{\int_{\sphere}f_Rv^p}\,\frac{f_Rv^p}{a(v)\det W(v)}\,.
\]
In local coordinates on $SO(n)$, the map $(R,v)\mapsto\Phi_R(v)$ is smooth with values in ${\mathcal X}$: the dependence on $v$ is analytic, and $R\mapsto f_R$ is smooth
since $f$ is smooth. Its derivative in $v$ is sectorial with domain ${\mathcal D}$ and equivalent graph norm by the argument above. The initial data $R\mapsto x_R$ are smooth
with values in ${\mathcal D}$ and satisfy the compatibility condition. By \cite[Theorem~8.3.4 and Corollaries~8.3.5, 8.3.8]{Lun95}, the corresponding solution
$h_R(\cdot,t)$ depends smoothly on $(R,t)$ with values in ${\mathcal D}$ for positive times in its interval of existence. Rotation invariance of the torsion problem gives
$h_R(x,t)=h(Rx,t)$ by uniqueness in the class of \cite[Theorem~8.1.1]{Lun95} (rotation by a fixed $R$ preserves that class). Fix now $e\in\sphere$. For $x$ in a neighbourhood of $e$ we can choose rotations $R(x)$, depending smoothly on $x$, such that $R(e)=I$ and $R(x)e=x$. Then $h(x,t)=h_{R(x)}(e,t)$, which is a smooth function of $(x,t)$ for $x$ near $e$ and $t>t_0$. Since $e$ is arbitrary, $h$ is smooth for $t>t_0$.

Smooth initial data satisfy the compatibility conditions in all the spaces ${\mathcal X}_k:=C^{2k,\alpha}(\sphere)$, ${\mathcal D}_k:=C^{2k+2,\alpha}(\sphere)$. The operators $P_h$ are sectorial also in these spaces, by differentiation of the resolvent equation and the $C^\alpha$ estimates, since the commutators are operators of lower order and can be absorbed by interpolation. Applying Lemma~\ref{l:areg} with $2k$ in place of $k$ and the local existence argument in $({\mathcal X}_k,{\mathcal D}_k)$ gives, by uniqueness in ${\mathcal D}$, $h\in C([t_0,t_0+\tau_k];{\mathcal D}_k)\cap C^1([t_0,t_0+\tau_k];{\mathcal X}_k)$ for some $\tau_k>0$. Repeated differentiation of $\partial_th=\Phi(h)$, using the smoothness of $\Phi:{\mathcal D}_j\cap\mathcal U\to {\mathcal X}_j$ and ${\mathcal X}_j={\mathcal D}_{j-1}$ for $j\ge1$, gives $h\in C^j([t_0,t_0+\tau_k];C^{2k+2-2j,\alpha}(\sphere))$ for $0\le j\le k+1$. Thus every space-time derivative extends continuously to $t=t_0$.

Finally, since $f$ is even, $h(-x,t)$ solves the same problem as $h(x,t)$ if $\Omega_0$ is origin-symmetric, and uniqueness gives $h(-x,t)=h(x,t)$.

\emph{(ii) Continuation.} We use the compactness argument underlying \cite[Proposition~8.2.1 and Lemma~8.2.2]{Lun95}. Under the assumptions of (ii), by the Arzel\`a--Ascoli theorem the closure ${\mathcal A}$ of $\{h(\cdot,t)\}_{t<T}$ in ${\mathcal D}$ is compact, it is contained in
$C^{2,\gamma}(\sphere)$, and $W\ge c\,I$, $h\ge c$ on ${\mathcal A}$, so that ${\mathcal A}\subset\mathcal U$. Since $\alpha<\gamma$, the compatibility condition holds at every $\bar u\in {\mathcal A}$.
Covering ${\mathcal A}$ by finitely many of the balls given by \cite[Theorem~8.1.1]{Lun95}, we find $0<\tau_0<T$ such that, for every $t_0<T$, the problem with datum
$h(\cdot,t_0)$ at time $t_0$, which is smooth and hence compatible, has a solution on $[t_0,t_0+\tau_0]$. For $t_0=T-\tau_0/2$, by uniqueness this solution
coincides with $h$ on $[t_0,T)$, and it is smooth by the regularity argument in (i). This extends $h$ to $[0,T+\tau_0/2)$.
\end{proof}

\section{\texorpdfstring{Subharmonicity of $\sqrt P$}{Subharmonicity of sqrt(P)}}\label{sec:P}

In this section we establish the properties of the $P$-function which are needed in the estimate of the abrasion speed.

\begin{theorem}\label{t:P}
Let $\Omega\subset\R^n$, $n\ge2$, be a bounded domain with smooth boundary, let $u$ be its torsion function, and let
\[
P:=|\nabla u|^2+\frac2n\,u\,.
\]
Then $\sqrt P$ is smooth in $\overline\Omega$ and subharmonic in $\Omega$, and it is harmonic only if $\Omega$ is a ball. Consequently, if $\psi$ is the harmonic function
in $\Omega$ with $\psi=|\nabla u|$ on $\partial\Omega$, then
\begin{equation}\label{f:Xi}
\partial_\nu\psi+H\,|\nabla u|\le\frac{n-1}{n}\qquad\text{on }\partial\Omega\,,
\end{equation}
where $\nu$ is the outer unit normal and $H$ is the sum of the principal curvatures of $\partial\Omega$. If equality holds at some point of $\partial\Omega$,
then $\Omega$ is a ball.
\end{theorem}

The classical $P$-function of Payne for the torsion problem \cite{Pa68} (see also \cite{Sp81}) is subharmonic, since
$\Delta P=2|\nabla^2u|^2-\frac2n\ge0$ by the Cauchy--Schwarz inequality. Theorem~\ref{t:P} gives a stronger property, namely the subharmonicity of $\sqrt P$, whose boundary values are $|\nabla u|$. The argument is reminiscent of the classical results of Stein and Weiss \cite{SW60} for powers of the modulus of the gradient of harmonic functions (see Remark~\ref{r:Pplane}). In Section~\ref{sec:speed} we shall use the subharmonicity of $\sqrt P$ and the expression of its normal derivative to control the nonlocal term in the evolution of the abrasion speed. For a ball, equality holds in~\eqref{f:Xi} at every point.

\begin{proof}[Proof of Theorem~\ref{t:P}]
Let $M:=\nabla^2u+\frac1n I$, so that $\trace M=0$. Then $\nabla P=2M\nabla u$ and, since $\Delta u=-1$,
\[
\Delta P=2|\nabla^2u|^2-\frac2n=2|M|^2\,.
\]
We have $P>0$ in $\overline\Omega$, since $u>0$ in $\Omega$ and $|\nabla u|>0$ on $\partial\Omega$ by Hopf's lemma; hence $Q:=\sqrt P$ is smooth in
$\overline\Omega$, and
\[
\Delta Q=\frac{2P\,\Delta P-|\nabla P|^2}{4P^{3/2}}=\frac{P|M|^2-|M\nabla u|^2}{P^{3/2}}\,.
\]
Since $|M\nabla u|^2\le |M|^2|\nabla u|^2$, we obtain
\[
\Delta Q\ge\frac{|M|^2}{P^{3/2}}\big(P-|\nabla u|^2\big)=\frac{2u|M|^2}{n\,P^{3/2}}\ge0\,.
\]
Since $u>0$ in $\Omega$, if $\Delta Q\equiv0$ then $M\equiv0$, i.e.\ $u(x)=\frac{c-|x-x_0|^2}{2n}$ for some $c>0$ and $x_0\in\R^n$, and $\Omega=B_{\sqrt c}(x_0)$.

On $\partial\Omega$ we have $Q=|\nabla u|$ and, since $\nabla u=-|\nabla u|\nu$,
\[
\partial_\nu Q=\frac{\partial_\nu P}{2|\nabla u|}=\frac{2M\nabla u\cdot\nu}{2|\nabla u|}=-u_{\nu\nu}-\frac1n=\frac{n-1}n-H|\nabla u|\,,
\]
where in the last equality we have used the boundary identity $\Delta u=u_{\nu\nu}+H\partial_\nu u=-1$. The function $\psi-Q$ is superharmonic and vanishes on $\partial\Omega$, so that $\psi-Q\ge0$ in $\Omega$ and
$\partial_\nu\psi\le\partial_\nu Q$ on $\partial\Omega$, which is~\eqref{f:Xi}. If $\Omega$ is not a ball, then $\psi-Q>0$ in $\Omega$ by the strong maximum
principle, and Hopf's lemma gives $\partial_\nu\psi<\partial_\nu Q$ at every point of $\partial\Omega$.
\end{proof}

\begin{remark}\label{r:Pplane}
In terms of the Dirichlet-to-Neumann map $\mathcal N_\Omega$ of $\Omega$, \eqref{f:Xi} reads $\mathcal N_\Omega(|\nabla u|)\le\frac{n-1}n-H|\nabla u|$.
Since $\int_{\partial\Omega}\mathcal N_\Omega(\varphi)=0$ for every $\varphi$, integrating~\eqref{f:Xi} over $\partial\Omega$ gives
$\int_{\partial\Omega}H|\nabla u|\le\frac{n-1}n\haus(\partial\Omega)$, with equality only for balls.

The analogy with \cite{SW60} extends to the range of the exponents. Indeed, with the notation of the proof of Theorem~\ref{t:P}, $M$ is the Hessian of the harmonic function $u+\frac{|x|^2}{2n}$ and, since it is symmetric and trace free, $|M\nabla u|^2\le\frac{n-1}n|M|^2|\nabla u|^2$. Hence, for $0<q\le2$,
\[
\Delta P^{q/2}=qP^{\frac q2-2}\big(P|M|^2-(2-q)|M\nabla u|^2\big)\ge qP^{\frac q2-1}|M|^2\Big(1-(2-q)\frac{n-1}n\Big)\,,
\]
so that $P^{q/2}$ is subharmonic for every $q>0$ with $q\ge\frac{n-2}{n-1}$, as is the power $|\nabla v|^q$ for a harmonic function $v$. Similarly, for $n=2$ the function $\log P$ is subharmonic. For $n\ge3$ the lower bound on $q$ is optimal: if $\Omega$ is an ellipsoid of revolution different from a ball, then the last inequality is an equality at the two boundary points on the axis of revolution.
\end{remark}

\section{\texorpdfstring{Bounds for the abrasion speed}{Bounds for the abrasion speed}}\label{sec:speed}

This section is devoted to the proof of the following result.

\begin{theorem}\label{t:speed}
Let $h$ be a smooth solution of~\eqref{f:flow} on $[0,T)$, with $\Omega_0$ origin-symmetric and $0<T\le+\infty$. Then the abrasion speed $\sigma$ defined in~\eqref{f:sigma-def} satisfies the following bounds on $\sphere\times[0,T)$:
\begin{itemize}
\item[(i)] $\sigma$ is bounded from above by a constant depending only on $n$, $p$, $f$ and $\Omega_0$;
\item[(ii)] $\sigma$ is bounded from below by a positive constant depending only on $n$, $p$, $f$ and $\Omega_0$.
\end{itemize}
Moreover, there exist $\beta\in(0,1)$ and $c_1,C>0$, depending only on $n$, $p$, $f$ and $\Omega_0$, such that for every $t\in[0,T)$:
\begin{itemize}
\item[(iii)] $\partial\Omega_t$ is strictly convex and of class $C^{1,\beta}$, with $C^{1,\beta}$ bounds and modulus of strict convexity independent of $t$;
\item[(iv)] $|\nabla u_t|\ge c_1$ on $\partial\Omega_t$, and $C^{-1}\le\curv\le C$.
\end{itemize}
\end{theorem}

In the rest of the section $h$ is a smooth solution of~\eqref{f:flow} on $[0,T)$, with $\Omega_0$ origin-symmetric, and $\delta$, $D$ are the constants of
Lemma~\ref{l:basic}(ii).

For the upper bound we apply the maximum principle to the quotients
\[
q_\e:=\frac{\sigma}{h-\e}\,,\qquad 0\le\e<\min_{\sphere}h(\cdot,t)\,,
\]
with a fixed $\e\in(0,\delta)$, and for the lower bound to $\sigma h^m$, with $m$ large. Lemma~\ref{l:evol} gives the evolution equation for $\log\sigma$. Its nonlocal term $\partial_t\log a$ is estimated in Lemma~\ref{l:dil} by comparing the shape derivative of the torsion function with combinations of the harmonic function $\Psi$ generated by dilations and the subharmonic functions of Theorem~\ref{t:P} and Lemma~\ref{l:sub}. The shift $\e>0$ and the weight $h^m$ then yield the two bounds, and the geometric consequences follow from the regularity theory of \cite{CF26}, recalled in Proposition~\ref{p:reg}.

We shall use the maximum principle in the following form, due to Hamilton (see \cite[Lemma~3.5]{Ha86}).

\begin{lemma}\label{l:hamilton}
Let $N$ be a compact manifold, $\varphi\in C^\infty(N\times[0,T))$, and set $M(t):=\max_N\varphi(\cdot,t)$. Then $M$ is locally Lipschitz and, at every $t$ where
$M$ is differentiable, $M'(t)=\partial_t\varphi(x,t)$ at each maximum point $x$ of $\varphi(\cdot,t)$. In particular:
\begin{itemize}
\item[(i)] if $\partial_t\varphi(x,t)<0$ at every maximum point $x$ whenever $M(t)>L$, then $M\le\max\{M(0),L\}$ on $[0,T)$;
\item[(ii)] if $\partial_t\varphi(x,t)\le F(M(t))$ at every maximum point $x$, for a locally Lipschitz function $F$, then $M\le z$ on the common interval of existence,
where $z'=F(z)$ and $z(0)=M(0)$.
\end{itemize}
The corresponding statements hold for minima, with reversed inequalities and with $\max$ replaced by $\min$ in (i).
\end{lemma}

\begin{lemma}\label{l:evol}
Along the flow we have
\begin{equation}\label{f:evol}
\partial_t\log\sigma=-(n-1)+w^{ij}\nabla_{ij}\sigma+\sigma H-\partial_t\log a+p\,\partial_t\log h+\frac{\partial_t\cF}{\cF}\,.
\end{equation}
\end{lemma}

\begin{proof}
Since $\partial_th=h-\sigma$, we have $\partial_tw_{ij}=w_{ij}-\nabla_{ij}\sigma-\sigma\delta_{ij}$. By~\eqref{f:sigma},
$\log\sigma=\log(\cF f)+p\log h-\log\det W-\log a$, and
$\partial_t\log\det W=w^{ij}\partial_tw_{ij}=(n-1)-w^{ij}\nabla_{ij}\sigma-\sigma H$.
\end{proof}

The normalization term satisfies
\begin{equation}\label{f:zetadot}
\frac{\partial_t\cF}{\cF}=p\left(\frac{\int_{\sphere}fh^p q_0}{\int_{\sphere}fh^p}-1\right)\ge0\,,
\end{equation}
where $q_0=\sigma/h$. Indeed, by~\eqref{f:dissip},
\[
p\int_{\sphere}fh^{p-1}(h-\sigma)=\frac{d}{dt}\int_{\sphere}fh^p=p\,\haus(\sphere)\,\frac{d}{dt}\E(\Omega_t)\le0\,.
\]
To estimate the nonlocal term at the minimum points of $\sigma h^m$ we use the following subharmonic function.

\begin{lemma}\label{l:sub}
Let $t\in[0,T)$, $\Omega=\Omega_t$, $u=u_t$, let $\Psi$ be the harmonic function in Lemma~\ref{l:shape}(iii), and let $Q:=\sqrt P$. For every $m\ge0$ the function $S:=Q^{1+m}\Psi^{-m}$ is smooth in $\overline\Omega$ and
subharmonic in $\Omega$. At the boundary point $\nabla h(x,t)$ we have $S=\sqrt a\,h^{-m}$ and
\begin{equation}\label{f:dS}
\partial_\nu S=-(1+m)h^{-m}\Big(u_{\nu\nu}+\frac1n\Big)+m\,h^{-m-1}\big(|\nabla u|+\nabla^2u(\nu,X)\big)\,.
\end{equation}
\end{lemma}

\begin{proof}
By Lemma~\ref{l:shape}(iii), $\Psi$ is harmonic, with boundary values $|\nabla u|\,X\cdot\nu>0$. Hence $\Psi>0$ in $\overline\Omega$, where also $Q>0$. The function $F(q,r):=q^{1+m}r^{-m}=r\,(q/r)^{1+m}$ is convex on
$(0,+\infty)^2$, being the perspective of the convex function $q\mapsto q^{1+m}$, and it is increasing in $q$. Since $\Delta Q\ge0$ by Theorem~\ref{t:P} and $\Delta\Psi=0$, we get
\[
\Delta S=F_q\,\Delta Q+F_r\,\Delta\Psi+\sum_iD^2F(Q,\Psi)\big[(\partial_iQ,\partial_i\Psi),(\partial_iQ,\partial_i\Psi)\big]\ge0\,.
\]
At $\nabla h(x,t)$ we have $Q=|\nabla u|=\sqrt a$ and $\Psi=\sqrt a\,h$. Thus $S=\sqrt a\,h^{-m}$ and $\partial_\nu S=(1+m)h^{-m}\partial_\nu Q-m\,h^{-m-1}\partial_\nu\Psi$, and~\eqref{f:dS} follows from
$\partial_\nu Q=-u_{\nu\nu}-\frac1n$ (see Section~\ref{sec:P}) and Lemma~\ref{l:shape}(iii).
\end{proof}

The next lemma provides the estimates for the nonlocal term $\partial_t\log a$ in~\eqref{f:evol}.

\begin{lemma}\label{l:dil}
Let $t\in[0,T)$. Then:
\begin{itemize}
\item[(i)] at every maximum point of $q_\e(\cdot,t)$, for $0\le\e<\min_{\sphere}h(\cdot,t)$,
\[
\partial_t\log a\ge 2(1-q_\e)+\frac{2\e q_\e}{n\sqrt a}\,;
\]
\item[(ii)] at every minimum point of $(\sigma h^m)(\cdot,t)$, for $m\ge0$,
\[
\partial_t\log a\le 2+\frac{2m\sigma}h-\frac{2(1+m)\sigma}{n\sqrt a}\,.
\]
\end{itemize}
\end{lemma}

\begin{proof}
We fix $t$ and use the notation of Lemma~\ref{l:shape}, writing $z:=\nabla h(x,t)$ for the boundary point with normal $x$, so that $\sqrt{a(x,t)}=|\nabla u(z)|$.

(i) Let $x$ be a maximum point of $q_\e(\cdot,t)$, and set $\lambda:=q_\e(x,t)$. Since $\sigma\le\lambda(h-\e)$, with equality at $x$,
the function $g:=\partial_th-(1-\lambda)h-\lambda\e$ is nonnegative on $\sphere$ and vanishes at $x$. Hence $\sgrad g(x)=0$, and by Lemma~\ref{l:shape}(ii)
\[
\partial_t\nabla h(x,t)=(1-\lambda)z+\lambda\e\,\nu(z)\,.
\]
Let $Q:=\sqrt P$ for $\Omega=\Omega_t$, and set
\[
v:=\dot u-(1-\lambda)\Psi-\lambda\e Q\,.
\]
Since $\dot u$ and $\Psi$ are harmonic, $Q$ is subharmonic and $\lambda>0$, the function $v$ is superharmonic. By Lemma~\ref{l:shape}(i),(iii) and
$Q=|\nabla u|$ on $\partial\Omega$, its boundary values satisfy $v\circ\nabla h=\sqrt a\,g\ge0$, with $v(z)=0$. Hence $v\ge0$ in $\Omega$, and
$\partial_\nu v(z)\le0$. By the computation of $\partial_\nu Q$ in the proof of Theorem~\ref{t:P}, this reads
\[
\partial_\nu\dot u(z)\le(1-\lambda)\partial_\nu\Psi(z)-\lambda\e\Big(u_{\nu\nu}(z)+\frac1n\Big)\,.
\]
By Lemma~\ref{l:shape}(ii),(iii), at $(x,t)$ we obtain
\[
\begin{aligned}
\partial_t\sqrt a
&=-(1-\lambda)\nabla^2u(z)[\nu(z),z]-\lambda\e\,u_{\nu\nu}(z)-\partial_\nu\dot u(z)\\
&\ge(1-\lambda)|\nabla u(z)|+\frac{\lambda\e}n\,.
\end{aligned}
\]
The claim follows upon dividing by $\sqrt a$ and multiplying by $2$.

(ii) Let now $x$ be a minimum point of $(\sigma h^m)(\cdot,t)$, and let $\lambda>0$ be the minimum. Since $\sigma\ge\lambda h^{-m}$, with equality at $x$, the function
$\partial_th-h+\lambda h^{-m}$ is nonpositive on $\sphere$ and vanishes at $x$, together with its gradient. Since $\sgrad h(x,t)=z-h\,\nu(z)$, by Lemma~\ref{l:shape}(ii)
\[
\partial_t\nabla h(x,t)=z-\lambda V\,,\qquad V:=\sgrad(h^{-m})+h^{-m}\nu(z)=-m\,h^{-m-1}z+(1+m)\,h^{-m}\nu(z)\,.
\]
Let $S$ be the function of Lemma~\ref{l:sub}, and set $v:=\dot u-\Psi+\lambda S$. This function is subharmonic, and its boundary values satisfy $v\circ\nabla h=\sqrt a\,(\partial_th-h+\lambda h^{-m})\le0$, with $v(z)=0$.
Hence $\partial_\nu v(z)\ge0$, i.e.\ $\partial_\nu\dot u(z)\ge\partial_\nu\Psi(z)-\lambda\,\partial_\nu S(z)$, and at $(x,t)$ we obtain
\[
\begin{aligned}
\partial_t\sqrt a&=-\nabla^2u(z)[\nu(z),z-\lambda V]-\partial_\nu\dot u(z)\\
&\le-\nabla^2u(z)[\nu(z),z]-\partial_\nu\Psi(z)+\lambda\big(\nabla^2u(z)[\nu(z),V]+\partial_\nu S(z)\big)\\
&=|\nabla u(z)|+\lambda\Big(m\,h^{-m-1}|\nabla u(z)|-\frac{1+m}n\,h^{-m}\Big)\,,
\end{aligned}
\]
where in the last equality we have used Lemma~\ref{l:shape}(iii) and~\eqref{f:dS}. Since $\lambda h^{-m}=\sigma$ at $(x,t)$, the claim follows upon dividing by $\sqrt a$ and multiplying by $2$.
\end{proof}

For $\e=0$, (i) reads $\partial_t\log a\ge2\,\partial_th/h$ at the maximum points of $q_0$, and the right-hand side is the value of $\partial_t\log a$ when the body evolves by dilations. For the stationary ball, with $f$ constant, equality holds in both (i) and (ii).

The last part of Theorem~\ref{t:speed} relies on the regularity theory for the Minkowski problem for torsion, which we recall in the form needed here.

\begin{proposition}\label{p:reg}
Let $V\subset\R^n$ be a convex domain with $B_{r_0}(0)\subset V\subset B_{R_0}(0)$ and with first variation measure $\fvm_V=g\,\Hs$, where $0<c_0\le g\le C_0$. Then $\partial V$ is strictly convex and of class $C^{1,\beta}$ for some $\beta\in(0,1)$, and the torsion function $u_V$ satisfies $|\nabla u_V|\ge c_1>0$ on $\partial V$. The constants $\beta$ and $c_1$, the $C^{1,\beta}$ bounds and the modulus of strict convexity of $\partial V$ depend only on $n$, $c_0$, $C_0$, $r_0$ and $R_0$.
\end{proposition}

This is proved in \cite[Proposition~63]{CF26}; for the modulus of strict convexity see \cite[Lemma~60]{CF26} if $n\ge3$, and \cite[Proposition~58]{CF26} if $n=2$.

\begin{proof}[Proof of Theorem~\ref{t:speed}]
\emph{-- Upper bound for $\sigma$.} Set $\e:=\delta/2$, and fix $t\in[0,T)$. At a maximum point $x$ of $q_\e(\cdot,t)$, we have
$\nabla^2\sigma\le q_\e\nabla^2h$, since $\sigma-q_\e(x,t)(h-\e)\le0$ vanishes there. Thus
\[
w^{ij}\nabla_{ij}\sigma\le q_\e\,w^{ij}\nabla_{ij}h=q_\e\big((n-1)-hH\big)\,.
\]
Here and below, the differential inequalities at an extremal point are evaluated at $(x,t)$. Since $q_0\le q_\e\le q_\e(x,t)$ on $\sphere$, by~\eqref{f:zetadot} we have
\[
p\,\partial_t\log h+\frac{\partial_t\cF}{\cF}\le p+p(q_\e-1)=p q_\e\,.
\]
By~\eqref{f:evol}, $\sigma=q_\e(h-\e)$ and Lemma~\ref{l:dil}(i),
\[
\partial_t\log\sigma\le(n+1)(q_\e-1)-\e q_\e H-\frac{2\e q_\e}{n\sqrt a}+p q_\e\,.
\]
Since $\partial_t\log(h-\e)=(h-\sigma)/(h-\e)>1-q_\e$, we obtain
\[
\partial_t\log q_\e<q_\e\Big(n+2+p-\e H-\frac{2\e}{n\sqrt a}\Big)\,.
\]
If the bracket is nonnegative, then $H\le(n+2+p)/\e$ and $\sqrt a\ge2\e/(n(n+2+p))$. Hence $\curv\le(H/(n-1))^{n-1}$ is bounded, and by~\eqref{f:sigma}, $h-\e\ge\e$ and Lemma~\ref{l:basic}(ii), $q_\e\le L$ for a constant $L$ depending only on $n$, $p$, $f$ and $\Omega_0$. Hence, if $\max_{\sphere}q_\e(\cdot,t)>L$, the bracket is negative and $\partial_tq_\e<0$ at every maximum point. By Lemma~\ref{l:hamilton}(i),
\[
\sigma\le Dq_\e\le D\max\Big\{\frac{2\max\sigma(\cdot,0)}{\delta},L\Big\}\,.
\]

\emph{-- Lower bound for $\sigma$.} We fix $m\ge0$ such that $\kappa:=m+p-(n+1)>0$. Let $x$ be a minimum point of $(\sigma h^m)(\cdot,t)$, and let $\lambda$ be the minimum. Since
$\sigma-\lambda h^{-m}$ attains its minimum at $x$, and $w^{ij}\nabla_{ij}h=(n-1)-hH$, at $(x,t)$ we have
\[
w^{ij}\nabla_{ij}\sigma\ge\lambda\,w^{ij}\nabla_{ij}(h^{-m})\ge-m\lambda h^{-m-1}\big((n-1)-hH\big)\ge-m(n-1)\frac\sigma h\,.
\]
We insert this inequality and Lemma~\ref{l:dil}(ii) in~\eqref{f:evol}, and we neglect the nonnegative terms $\sigma H$ and $2(1+m)\sigma/(n\sqrt a)$. Since $\partial_t\log h=1-\sigma/h$, we obtain
\begin{equation}\label{f:lower}
\begin{aligned}
\partial_t\log(\sigma h^m)&\ge-(n-1)-m(n-1)\frac\sigma h-2-\frac{2m\sigma}h+(p+m)\Big(1-\frac\sigma h\Big)+\frac{\partial_t\cF}{\cF}\\
&=\kappa-\big(m(n+2)+p\big)\frac\sigma h+\frac{\partial_t\cF}{\cF}\,.
\end{aligned}
\end{equation}
By~\eqref{f:zetadot} the last term is nonnegative, and $\sigma/h=\lambda h^{-m-1}\le\lambda\delta^{-m-1}$. Hence $\partial_t(\sigma h^m)(x,t)>0$ whenever $\lambda<\kappa\delta^{m+1}/(m(n+2)+p)$, and
Lemma~\ref{l:hamilton}(i) for minima gives
\[
\sigma h^m\ge\min\Big\{\min_{\sphere}\,(\sigma h^m)(\cdot,0)\,,\ \frac{\kappa\,\delta^{m+1}}{m(n+2)+p}\Big\}\qquad\text{on }\sphere\times[0,T)\,.
\]
Taking for instance $m=n+2$, since $h\le D$ we obtain a positive lower bound for $\sigma$ which depends only on $n$, $p$, $f$ and $\Omega_0$.

\emph{-- Geometric consequences.} By the above bounds and~\eqref{f:sigma}, on $[0,T)$ the measure $\fvm_{\Omega_t}$ has a density with respect to $\Hs$ bounded between two positive constants,
which depend only on $n$, $p$, $f$ and $\Omega_0$, and $B_\delta(0)\subset\Omega_t\subset B_D(0)$. Hence Proposition~\ref{p:reg} gives (iii) and $|\nabla u_t|\ge c_1$ on $\partial\Omega_t$, with constants depending only on the same data. Finally, $\curv=\sigma a/(\cF fh^p)$, with $c_1^2\le a\le D^2$ by Lemma~\ref{l:basic}(ii).
\end{proof}

We note for later use that $h$ is uniformly Lipschitz in space and time, since $|\nabla h|\le D$ and $|\partial_th|=|h-\sigma|\le C$. By~\eqref{f:zeta} and $h\ge\delta$, also $\cF$ is uniformly Lipschitz in time.

\section{\texorpdfstring{Proof of Theorem~\ref{t:global}}{Proof of Theorem 1}}\label{sec:cont}

We first prove the H\"older regularity of $a$, which reduces the continuation of the flow to a bound for the Hessian of solutions to a parabolic Monge--Amp\`ere equation.

We write
$C^{\alpha,\alpha/2}(\sphere\times I)$ for the space of functions
$\varphi$ with $|\varphi(x,t)-\varphi(y,s)|\le C(|x-y|^\alpha+|t-s|^{\alpha/2})$, and $C^{2+\alpha,1+\alpha/2}(\sphere\times I)$ for the space of functions which belong to $C^{\alpha,\alpha/2}(\sphere\times I)$ together with their spatial derivatives up to order two and their time derivative. We use the same notation for functions defined on subsets of $\R^{n-1}\times\R$, and we write $|X-Y|_{\mathrm{par}}:=|x-y|+|t-s|^{1/2}$ for $X=(x,t)$ and $Y=(y,s)$.

\begin{lemma}\label{l:holder}
Let $h$ be a smooth solution of~\eqref{f:flow} on $[0,T)$, with $\Omega_0$ origin-symmetric and $0<T\le+\infty$. Then, for some $\alpha\in(0,1)$,
$a\in C^{\alpha,\alpha/2}(\sphere\times[0,T))$, with a bound depending only on $n$, $p$, $f$ and $\Omega_0$.
\end{lemma}

\begin{proof}
In the proof, $C$ denotes constants independent of $s$ and $t$. Theorem~\ref{t:speed}(iii) and the boundary estimates for the torsion function give a
uniform $C^\beta$ bound for $\nabla u_t$. By Theorem~\ref{t:speed}(iv), the density of the surface area measure is bounded between two positive constants.
Step~2 in \cite[proof of Proposition~64]{CF26} uses only these bounds and Theorem~\ref{t:speed}(iii), and not the H\"older continuity of the density, and it gives a uniform
$C^\gamma$ bound for $\nabla h(\cdot,t)$. Thus, for some $\beta,\gamma\in(0,1)$,
\[
\|\nabla u_t\|_{C^\beta(\overline{\Omega_t})}
+\|\nabla h(\cdot,t)\|_{C^\gamma(\sphere)}\le C\,.
\]

\emph{-- Spatial estimate.} By combining the above H\"older bounds we have
\[
|a(x,t)-a(y,t)|\le C|x-y|^{\beta\gamma}\,.
\]
\emph{-- Time estimate.} Let $0\le s<t<T$ and $\eta:=t-s$. Since $a$ is bounded, we may assume that $\eta$ is small. The idea is to compare the two torsion functions in the intersection of their domains, and then to use the interior estimates for harmonic functions. Since $|\partial_th|=|h-\sigma|\le C$ by Theorem~\ref{t:speed}(i),
$\|h(\cdot,t)-h(\cdot,s)\|_\infty\le C\eta$. Interpolation with the uniform $C^{1,\gamma}$ bound gives, for $\eta\le1$,
\[
\|\sgrad h(\cdot,t)-\sgrad h(\cdot,s)\|_\infty\le C\eta^{\gamma/(1+\gamma)}\,.
\]
Thus, for $x\in\sphere$, the points $p_t:=\nabla h(x,t)$ and $p_s:=\nabla h(x,s)$ satisfy
$|p_t-p_s|\le C\eta^{\gamma/(1+\gamma)}$.

The Hausdorff distance between $\Omega_t$ and $\Omega_s$ is at most $C\eta$. Let $U:=\Omega_t\cap\Omega_s$. At a point
$y\in\partial\Omega_t\cap\overline{\Omega_s}$, the supporting hyperplane of $\Omega_t$ at $y$ is at distance at most $C\eta$ from a parallel supporting
hyperplane of $\Omega_s$. Hence $\dist(y,\partial\Omega_s)\le C\eta$, and $u_s(y)\le C\eta$ by the gradient bound in Lemma~\ref{l:basic}(ii). The same holds with
$s$ and $t$ exchanged, so the maximum principle for the harmonic function $u_t-u_s$ gives $\|u_t-u_s\|_{L^\infty(U)}\le C\eta$.

Let $\theta:=\eta^{1/(1+\beta)}$ and $z:=(1-\theta)p_t$. By convexity, $B_{\theta\delta}(z)\subset\Omega_t$. Moreover $p_t=q+e$ with
$q\in\overline{\Omega_s}$ and $|e|\le C\eta$, so that $B_{\theta\delta-C\eta}(z)\subset\Omega_s$. For $\eta$ small,
$B_{\theta\delta/2}(z)\subset U$, and the interior gradient estimate for harmonic functions gives
$|\nabla u_t(z)-\nabla u_s(z)|\le C\eta/\theta$. Since $|p_t-z|\le D\theta$ and
$|p_s-z|\le C(\theta+\eta^{\gamma/(1+\gamma)})$, we obtain
\[
|\nabla u_t(p_t)-\nabla u_s(p_s)|
\le C\Big(\frac{\eta}{\theta}+\theta^\beta+\eta^{\beta\gamma/(1+\gamma)}\Big)
\le C\eta^{\beta\gamma/(1+\gamma)}\,.
\]
The same estimate holds for $|a(x,t)-a(x,s)|$. Since $\gamma\le1$, the claim follows with $\alpha=\beta\gamma$.
\end{proof}

The continuation of the flow rests on the following bound. For $n=2$ it is elementary, since the radius of curvature is $\curv^{-1}$, which is bounded by Theorem~\ref{t:speed}(iv). For $n\ge3$ we postpone its proof to Appendix~\ref{app:radii}, since it is obtained by adapting the regularity techniques for the parabolic Monge--Amp\`ere equation recalled in the Introduction.

\begin{proposition}\label{p:bounded-radii}
Let $h$ be a smooth solution of~\eqref{f:flow} on $[0,T)$, with $\Omega_0$ origin-symmetric and $0<T\le+\infty$. Then the principal radii of $\partial\Omega_t$ are
bounded on $[0,T)$.
\end{proposition}

Once the principal radii are bounded from above, all the other estimates follow from the equation.

\begin{proposition}\label{p:radii}
Let $h$ be a smooth solution of~\eqref{f:flow} on $[0,T)$, with $\Omega_0$ origin-symmetric and $0<T\le+\infty$, and assume that the principal radii of $\partial\Omega_t$ are bounded from above on $[0,T)$. Then $W(h)$ is bounded from below by a positive multiple of $I$, and $h(\cdot,t)$ is bounded in $C^k(\sphere)$ uniformly on $[0,T)$ for every $k\in\N$. If $T<+\infty$, $h$ extends smoothly to $[0,T+\e)$ for some $\e>0$.
\end{proposition}

\begin{proof}
\emph{-- Lower bound for the radii.} Let $\Lambda$ be an upper bound for the principal radii. By Theorem~\ref{t:speed}(iv), the product of the principal radii is $\curv^{-1}\ge C^{-1}$, so that
the radii are bounded from below by $\lambda:=C^{-1}\Lambda^{2-n}$.

\emph{-- Extension of the operator.} By Lemma~\ref{l:holder} and~\eqref{f:sigma}, $h$ solves
\[
\partial_th=h-\frac{b(x,t)}{\det\big(\nabla^2h+h\,I\big)}\,,\qquad b:=\frac{\cF fh^p}{a}\in C^{\alpha,\alpha/2}(\sphere\times[0,T))\,,
\]
with $b$ bounded from below by a positive constant. Indeed, by the observation at the end of Section~\ref{sec:speed}, $h$ and $\cF$ are uniformly Lipschitz, and $a$ is H\"older continuous and bounded away from zero. In a local chart on $\sphere$, with relatively compact domain and a smooth orthonormal frame, write
$W(h)=L_x(D^2h)+S(x,t)$, where $L_x(M)=J_x^TMJ_x$ for a smooth invertible matrix $J_x$, and $S$ depends smoothly on $x$, $h$ and $Dh$.
The functions $h$ and $Dh$ belong to $C^{\alpha,\alpha/2}$ with uniform bounds: $W\le\Lambda I$ and the bounds for $h$ and $Dh$ give a spatial bound for $D^2h$,
while interpolation of the spatial $C^2$ bound with $|\partial_th|\le C$ gives $\|Dh(\cdot,t)-Dh(\cdot,s)\|_\infty\le C|t-s|^{1/2}$ on smaller domains.
To extend the operator with uniform structural constants, let $\Gamma_0(N):=-(\det N)^{-1}$ for $N>0$, let
$\mathcal K:=\{N:\ (\lambda/2)I\le N\le2\Lambda I\}$, and define on all symmetric matrices
\[
\Gamma(M):=\inf_{N\in\mathcal K}\big\{\Gamma_0(N)+D\Gamma_0(N):(M-N)\big\}\,.
\]
The function $\Gamma_0$ is concave, and its derivatives $D\Gamma_0(N)=(\det N)^{-1}N^{-1}$ have uniform positive upper and lower bounds on the fixed set $\mathcal K$.
Thus $\Gamma$ is concave, globally Lipschitz and uniformly elliptic, and coincides with $\Gamma_0$ on $\mathcal K$. With $X=(x,t)$, the equation is
$\partial_th=\widehat{\mathcal G}(D^2h,X)$, where $\widehat{\mathcal G}(M,X):=h(X)+b(X)\Gamma(L_x(M)+S(X))$. This operator is uniformly parabolic and concave in $M$;
moreover the H\"older bounds on the coefficients and the global Lipschitz bound for $\Gamma$ give
\[
|\widehat{\mathcal G}(M,X)-\widehat{\mathcal G}(M,Y)|\le C|X-Y|_{\mathrm{par}}^\alpha(1+|M|)\,.
\]
The constants are uniform in the chart, and finitely many such charts cover $\sphere$.

\emph{-- H\"older estimate.} The interior $C^{2+\gamma,1+\gamma/2}$ estimates for concave uniformly parabolic equations with H\"older dependence on $(x,t)$ \cite{Wa92}, \cite[Theorem~14.7 and Corollary~14.9]{Lie96}, see also \cite{Kry87}, give, for any fixed $\ell>0$ with $2\ell<T$, a bound for $h$ in $C^{2+\gamma,1+\gamma/2}(\sphere\times[t_0+\ell,t_0+2\ell])$ for some $\gamma\in(0,1)$, uniformly in $t_0\ge0$ with $t_0+2\ell<T$. Together with smoothness on the initial compact interval, these estimates give the spatial $C^{2,\gamma}$ bound on $[0,T)$. If $T<+\infty$, continuation follows from Theorem~\ref{t:short}(ii), since $W\ge\lambda I$ and $h\ge\delta$.

\emph{-- Higher order estimates.} Suppose inductively that $h(\cdot,t)$ is uniformly bounded in $C^{k+2,\gamma}(\sphere)$, for some $k\ge0$ and $\gamma>0$. The proof of Lemma~\ref{l:areg}(i) gives a uniform $C^{k+1,\gamma}$ bound for $a(\cdot,t)$: the boundary charts and the Schauder constants are controlled by this bound for $h$, the radius bounds and the inner and outer radii. Interpolating with the time H\"older bound of Lemma~\ref{l:holder} and the time Lipschitz bound for $h$, we obtain $C^{\gamma',\gamma'/2}$ bounds for the spatial derivatives of $a$ up to order $k+1$ and of $h$ up to order $k+2$, for some $\gamma'\in(0,\gamma)$. Differentiation of the equation $k+1$ times in space and the linear interior Schauder estimates on the same translated time intervals (with a smaller exponent if necessary) give a uniform spatial $C^{k+3,\gamma'}$ bound away from the initial time. Smoothness on compact initial intervals completes the induction.
\end{proof}

\begin{proof}[Proof of Theorem~\ref{t:global}]
Let $h$ be the maximal smooth solution, defined on $[0,T^*)$, which is unique by Theorem~\ref{t:short}(i). If $T^*<+\infty$, the principal radii are bounded on
$[0,T^*)$ by Proposition~\ref{p:bounded-radii}, and Proposition~\ref{p:radii} contradicts the maximality of $T^*$. Hence $T^*=+\infty$.
\end{proof}

\begin{remark}[Negative exponents]\label{r:negative}
For origin-symmetric initial bodies, global existence holds also for $p<0$. Theorem~\ref{t:short} and Lemma~\ref{l:basic}(i) hold as before, with $e_p(r)=(r^p-1)/p$. On every interval $[0,T)$, with $T<+\infty$, the inequality $\partial_th\le h$ bounds $h$ from above, and conservation of torsion and symmetry give $h\ge\delta_T>0$ \cite[Proposition~11(iii)]{CF26}. The bounds for $\sigma$ are then obtained as in Theorem~\ref{t:speed}, with constants depending on $T$. Since now $\partial_t\cF/\cF\le0$ in~\eqref{f:zetadot}, in the upper bound $n+2+p$ is replaced by $n+2+|p|$. This bounds $q_0$ from above, and hence $\partial_t\cF/\cF$ from below, so that~\eqref{f:lower} with $m=0$ gives $\partial_t\log\sigma\ge-C_T$ at the minimum points of $\sigma(\cdot,t)$, where $C_T$ depends on $T$. The lower bound for $\sigma$ follows from Lemma~\ref{l:hamilton}(ii). The rest of the proof is unchanged. We do not address the asymptotic behaviour here.
\end{remark}

\section{\texorpdfstring{Proof of Theorem~\ref{t:asym}}{Proof of Theorem 2}}\label{sec:conv}

We shall use two inequalities of Brunn--Minkowski type for the torsional rigidity. The classical one states that $\tor^{1/(n+2)}$ is concave under Minkowski addition, with equality only for homothetic bodies (see \cite{Co05} and \cite[Proposition~7(vi)]{CF26}). The logarithmic one is the analogue for torsion of the volume inequality conjectured in \cite{BLYZ} (see also \cite[Sections~8.7 and~8.8]{BRF24}). For origin-symmetric convex bodies $K,L$ and
$\lambda\in(0,1)$, let $(1-\lambda)\cdot K+_0\lambda\cdot L$ be the Wulff shape of $h_K^{1-\lambda}h_L^\lambda$, i.e.\ the largest convex body whose support function is
not larger than $h_K^{1-\lambda}h_L^\lambda$. Liu, Lu and Sun \cite[Theorem~1.2]{LLS26}, building on \cite[Theorem~1.1]{OAI26}, proved that
\begin{equation}\label{f:logBM}
\tor\big((1-\lambda)\cdot K+_0\lambda\cdot L\big)\ge\tor(K)^{1-\lambda}\,\tor(L)^\lambda\,.
\end{equation}
The equality cases are characterized in \cite[Theorem~4.5]{LLS26}, but we shall not need this result.

We shall apply~\eqref{f:logBM} along the following families of bodies. Let $h$ be the support function of an origin-symmetric body $\Omega$ with smooth boundary of positive Gauss curvature, and let $\eta\in C^\infty(\sphere)$ be even. Since $W(h)>0$, for $|s|$ small we have $W(he^{s\eta})>0$, so that $h_s:=he^{s\eta}$ is the support function of a body $\Omega_s$ with the same properties. Moreover $h_{s_0}^{1-\lambda}h_{s_1}^\lambda=h_{(1-\lambda)s_0+\lambda s_1}$, that is,
\begin{equation}\label{f:logaff}
(1-\lambda)\cdot\Omega_{s_0}+_0\lambda\cdot\Omega_{s_1}=\Omega_{(1-\lambda)s_0+\lambda s_1}\,.
\end{equation}
Hence, by~\eqref{f:logBM}, the function $s\mapsto\log\tor(\Omega_s)$ is concave near $s=0$.

The above Brunn--Minkowski inequalities identify the stationary shape as the unique minimizer of~\eqref{f:entropy} on the corresponding level set of $\tor$.

\begin{lemma}\label{l:minE}
Let $\tor_0:=\tor(\Omega_0)$, let $\mathcal S$ be the class of origin-symmetric convex bodies $L$ with $\tor(L)=\tor_0$, and let $K\in\mathcal S$ be a solution of~\eqref{f:weq}.
Then $\E(L)>\E(K)$ for every $L\in\mathcal S$ with $L\ne K$.
\end{lemma}

\begin{proof}
Let $L\in\mathcal S$.

\emph{-- The case $p\ge1$.} If $p\ge1$, the classical Brunn--Minkowski inequality and the first variation formula give $\int_{\sphere}(h_L-h_K)\,d\fvm_K\ge0$. By convexity of $e_p$ and~\eqref{f:weq},
\[
\E(L)-\E(K)\ge\Sint fh_K^{p-1}(h_L-h_K)\ge0\,.
\]
For $p>1$ the first inequality is strict if $L\ne K$. If $p=1$ and $\E(L)=\E(K)$ for some $L\ne K$, the midpoint $M=(K+L)/2$ would have $\tor(M)>\tor_0$ by strictness of the classical inequality (the bodies are origin-symmetric and have equal torsion). Scaling $M$ down to torsion $\tor_0$ would strictly decrease $\E(M)=\E(K)$, a contradiction.

\emph{-- The case $0\le p<1$.} Let $0\le p<1$, and set $K_\lambda:=(1-\lambda)\cdot K+_0\lambda\cdot L$. We have $h_K^{1-\lambda}h_L^\lambda=h_K+\lambda\psi+O(\lambda^2)$ uniformly on $\sphere$,
with $\psi:=h_K\log(h_L/h_K)$. Since $\tor$ is monotone and $(n+2)$-homogeneous, and $h_K$ is bounded from below by a positive constant, the remainder changes
$\tor(K_\lambda)$ by a factor $1+O(\lambda^2)$, and the first variation formula for $\tor$ along Wulff shapes \cite[Theorem~4.1 and Corollary~4.2]{CoFi} gives
\[
\frac{d}{d\lambda}\tor(K_\lambda)\Big|_{\lambda=0^+}=\int_{\sphere}\psi\,d\fvm_K=\cF(h_K)\int_{\sphere}fh_K^p\log\frac{h_L}{h_K}\,,
\]
where we used~\eqref{f:weq}. By~\eqref{f:logBM}, $\tor(K_\lambda)\ge\tor_0=\tor(K)$ for $\lambda\in(0,1)$, so that the derivative is nonnegative. For $p>0$ the inequality $e_p(r)\ge\log r$ gives
\[
\E(L)-\E(K)=\Sint fh_K^p e_p(h_L/h_K)\ge\Sint fh_K^p\log(h_L/h_K)\ge0\,.
\]
The first inequality is strict if $L\ne K$, proving the assertion for $0<p<1$. For $p=0$, the derivative above is a positive multiple of $\E(L)-\E(K)$, and hence $\E(L)\ge\E(K)$.

\emph{-- Uniqueness for $p=0$.} Let $p=0$, and assume that $\E(L)=\E(K)$ for some $L\in\mathcal S$. Then also $L$ is a minimizer of $\E$ on $\mathcal S$, so that it solves~\eqref{f:weq}, by the variational argument in \cite[Remark~21]{CF26}, which does not use the uniqueness of the solution. Moreover, by \cite[Theorem~6]{CF26}, $K$ and $L$ are smooth, with positive Gauss curvature. Let $\eta:=\log(h_L/h_K)$. For $|\lambda|$ small, $h_Ke^{\lambda\eta}$ is the support function of a smooth body $\Omega_\lambda$, which coincides with $K_\lambda$ for $\lambda\ge0$, and $g(\lambda):=\log\tor(\Omega_\lambda)$ is a smooth function. We have $g'(0)=0$, since $\E(L)=\E(K)$, and $g(\lambda)\ge g(0)$ for $\lambda\ge0$ by~\eqref{f:logBM}; hence $g''(0)\ge0$. On the other hand, $g$ is concave near $0$, as observed after~\eqref{f:logaff}. Therefore $g''(0)=0$, and Lemma~\ref{l:tor}, whose proof is independent of the present section, implies that $\eta$ is constant. Thus $L$ is a dilate of $K$ and, since $\tor(L)=\tor(K)$, we conclude that $L=K$.
\end{proof}

\begin{proof}[Proof of Theorem~\ref{t:asym}(i)]
By Propositions~\ref{p:bounded-radii} and~\ref{p:radii} with $T=+\infty$, the principal radii lie in a fixed compact subinterval of $(0,+\infty)$, and the trajectory $\{h(\cdot,t):t\ge0\}$ is relatively compact in $C^\infty(\sphere)$, by the uniform spatial estimates and a diagonal argument. Its limit points are support functions of smooth origin-symmetric bodies with positive Gauss curvature and torsion $\tor_0:=\tor(\Omega_0)$.

By Lemma~\ref{l:basic}, $\E(\Omega_t)$ decreases to a finite limit $\mathcal E_\infty$. Since the dissipation in~\eqref{f:dissip} is integrable and $\cF$ is bounded, there is a sequence $t_i\to+\infty$ such that
\[
\int_{\sphere}\frac{(\cF fh^p-h\rho)^2}{h\rho}(\cdot,t_i)\longrightarrow0\,.
\]
Passing to a subsequence, $h(\cdot,t_i)\to h_K$ in $C^\infty(\sphere)$. By continuity of $a(h)$ (Lemma~\ref{l:areg}(ii)), $\det W(h)$ and $\cF(h)$, the last limit yields
\[
h_K\,a(h_K)\det W(h_K)=\cF(h_K)fh_K^p\,.
\]
Thus $K$ solves~\eqref{f:weq}. Moreover $\E(K)=\mathcal E_\infty$.

By Lemma~\ref{l:minE}, $K$ is the unique minimizer of $\E$ among origin-symmetric bodies of torsion $\tor_0$. It is also the unique origin-symmetric solution of~\eqref{f:weq}: if $L$ is such a solution, multiplying~\eqref{f:weq} by $h_L^p$ and integrating we get $(n+2)\tor(L)=(n+2)\tor_0$, and Lemma~\ref{l:minE}, applied to $L$ and to $K$, gives $L=K$. Any other limit point has entropy $\mathcal E_\infty$ and therefore coincides with $K$. Relative compactness now gives $h(\cdot,t)\to h_K$ in $C^\infty(\sphere)$.
\end{proof}

To prove Theorem~\ref{t:asym}(ii), we consider the linearized operator at a stationary shape. Let $K$ be an origin-symmetric solution of~\eqref{f:weq}, with smooth boundary of positive Gauss curvature. Let $\rho(h)$ denote the density of $\fvm_{\Omega_h}$, let $\Phi(h):=h-\cF(h)fh^p/\rho(h)$ be the map in the proof of Theorem~\ref{t:short}, so that~\eqref{f:flow} reads $\partial_th=\Phi(h)$, and set
$L_K:=\Phi'(h_K)$ and $\rho_K:=\rho(h_K)=\cF(h_K)fh_K^{p-1}$. On even functions we consider the scalar product
\[
\langle\varphi,\psi\rangle_K:=\frac1{\cF(h_K)}\Sint\frac{\rho_K}{h_K}\,\varphi\,\psi=\Sint fh_K^{p-2}\varphi\,\psi\,,
\]
with norm $\|\cdot\|_K$, which for $p=0$ is the one in \cite[Proposition~9]{CF26}, and the space $T_K:=\{\varphi\ \text{even}:\ \int_{\sphere}\rho_K\varphi=0\}$.
By~\eqref{f:weq}, $\Phi(h_K)=0$. Moreover, $\Phi(rh_K)=(r-r^{-n-1})h_K$ for $r>0$, by homogeneity, so that $L_Kh_K=(n+2)h_K$. This unstable direction is excluded by the conservation of torsion: $T_K$ is the tangent space at $h_K$ to the level set of $\tor$, and it does not contain $h_K$.

By~\eqref{f:dPhi}, for every support function $h$ of a smooth body with positive Gauss curvature, $\Phi'(h)$ is the sum of the operator
$\sigma w^{ij}\nabla_{ij}$, with $\sigma:=h-\Phi(h)$, and of an operator which is bounded from $H^1(\sphere)$ to $L^2(\sphere)$. Indeed, by~\eqref{f:da}, $a'(h)$ is the sum of a first order differential operator and of the Dirichlet-to-Neumann operator of $\Omega_h$, up to multiplication by smooth functions. Integrating by parts, we deduce that there exist $c,C>0$ such that
\begin{equation}\label{f:garding}
\langle L_K\varphi,\varphi\rangle_K\le-c\|\varphi\|_{H^1}^2+C\|\varphi\|_K^2\qquad\text{for every smooth even }\varphi\,.
\end{equation}

\begin{lemma}\label{l:gap}
Let $p\ge0$, and let $K$ be an origin-symmetric solution of~\eqref{f:weq}, with smooth boundary of positive Gauss curvature. For every smooth $\varphi\in T_K$ we have $\langle L_K\varphi,\varphi\rangle_K\le-p\,\|\varphi\|_K^2$. Moreover, there exists $\gamma_K>0$, depending on $K$, such that
\begin{equation}\label{f:strict}
\langle L_K\varphi,\varphi\rangle_K\le-(p+\gamma_K)\,\|\varphi\|_K^2\qquad\text{for every smooth }\varphi\in T_K\,.
\end{equation}
\end{lemma}

\begin{proof}
We have $\rho(h)\Phi(h)/(\cF(h)h)=\rho(h)/\cF(h)-fh^{p-1}$. We differentiate this identity at $h_K$, where $\Phi=0$, in the direction $\varphi\in T_K$, multiply by $\varphi$ and integrate. The term containing the derivative of $\cF$ vanishes,
since $\int_{\sphere}\rho_K\varphi=0$. Moreover, $\int_{\sphere}\varphi\,\rho'(h_K)\varphi=\tor''(h_K)[\varphi,\varphi]$, where $\tor(h):=\tor(\Omega_h)$, since $\tor'(h)\varphi=\int_{\sphere}\rho(h)\varphi$. Hence
\begin{equation}\label{f:Lquad}
\langle L_K\varphi,\varphi\rangle_K=\frac{\tor''(h_K)[\varphi,\varphi]}{\cF(h_K)\haus(\sphere)}-(p-1)\|\varphi\|_K^2\,.
\end{equation}
Let $\eta:=\varphi/h_K$. By~\eqref{f:logaff} and~\eqref{f:logBM}, the function $s\mapsto\log\tor(h_Ke^{s\eta})$ is concave near $s=0$. Since $\tor'(h_K)\varphi=0$, computing its second derivative at $s=0$ we get
\[
\tor''(h_K)[\varphi,\varphi]+\int_{\sphere}\rho_K\frac{\varphi^2}{h_K}\le0\,.
\]
The last integral equals $\cF(h_K)\haus(\sphere)\|\varphi\|_K^2$, and the first claim follows from~\eqref{f:Lquad}. The proof of~\eqref{f:strict} is given in Appendix~\ref{app:gap}.
\end{proof}

\begin{proof}[Proof of Theorem~\ref{t:asym}(ii)]
Let $K$ be the body in Theorem~\ref{t:asym}(i). Since it is smooth, with positive Gauss curvature, we can apply Lemma~\ref{l:gap}. Let $\gamma_K$ be the constant in~\eqref{f:strict}, let $\omega_0:=p+\gamma_K$, and fix $\omega\in(0,\omega_0)$ and $k\in\N$.

The function $\psi:=\partial_th$ is even and solves $\partial_t\psi=\Phi'(h(\cdot,t))\psi$. Moreover, by conservation of torsion, we have $\int_{\sphere}\rho(h(\cdot,t))\psi=0$. By (i), $h(\cdot,t)$ converges to $h_K$ in $C^\infty(\sphere)$.
Below, $c$ is the constant in~\eqref{f:garding}, $C$ denotes positive constants, and $\e(t)$ denotes functions which tend to zero as $t\to+\infty$. In the decomposition of $\Phi'(h(\cdot,t))$ described before~\eqref{f:garding}, as $t\to+\infty$ the coefficients of the second order operator converge in $C^1$, and the second operator converges in the norm of
$\mathcal L(H^1(\sphere),L^2(\sphere))$. Indeed, after the pullback in the proof of Lemma~\ref{l:areg}(ii), whose coefficients converge in $C^j(\overline{B_1})$ for every $j$ by (i), the variational formulation and the $H^2$ regularity theory show that the Dirichlet-to-Neumann operator converges in $\mathcal L(H^{1/2},H^{-1/2})$ and in $\mathcal L(H^{3/2},H^{1/2})$, respectively, and hence, by interpolation, in $\mathcal L(H^1,L^2)$. Integrating by parts, for every smooth even $\varphi$ we get
\[
\big|\langle(\Phi'(h(\cdot,t))-L_K)\varphi,\varphi\rangle_K\big|\le\e(t)\|\varphi\|_{H^1}^2\,.
\]
Write $\psi=\varphi+b\,h_K$, with $\varphi\in T_K$ and $b=b(t)\in\R$. Then $|b|\le C\big|\int_{\sphere}(\rho_K-\rho(h(\cdot,t)))\psi\big|\le\e(t)\|\psi\|_K$, and the terms containing $b$ in $\langle L_K\psi,\psi\rangle_K$ are bounded by
$\e(t)\|\psi\|_{H^1}^2$. Let $\omega'\in(\omega,\omega_0)$. Taking a convex combination of~\eqref{f:strict}, with weight $1-\mu$, and of~\eqref{f:garding}, with weight $\mu>0$ small, for $t$ large we obtain
\[
\frac12\frac{d}{dt}\|\psi\|_K^2=\langle\Phi'(h(\cdot,t))\psi,\psi\rangle_K\le-\omega'\|\psi\|_K^2-(\mu c-\e(t))\|\psi\|_{H^1}^2\le-\omega'\|\psi\|_K^2\,.
\]
Thus $\|\partial_th(\cdot,t)\|_{L^2(\sphere)}\le Ce^{-\omega't}$. Since $\partial_th=\Phi(h)$ is bounded in every $C^j(\sphere)$, uniformly in time, interpolation gives $\|\partial_th(\cdot,t)\|_{C^k(\sphere)}\le Ce^{-\omega t}$, and the
claim follows by integration on $(t,+\infty)$.
\end{proof}

If $f$ is constant, on a spherical harmonic $\varphi$ of degree $k\ge1$ a direct computation gives
\[
L_K\varphi=\big(n+2-p-2k-k(k+n-2)\big)\varphi\,.
\]
Since the functions in $T_K$ are generated by the harmonics of even degree $k\ge2$, in this case the optimal value in~\eqref{f:strict} is $\gamma_K=n+2$, and~\eqref{f:strict} does not require the logarithmic inequality. If moreover $p=0$, by \cite[Theorem~1]{CF24} the ball $K$ is the only smooth origin-symmetric solution of~\eqref{f:eq}, and hence it is the unique minimizer in Theorem~\ref{t:asym}(i), by \cite[Remark~21 and Theorem~6]{CF26}. Therefore, for $f$ constant and $p=0$, Theorem~\ref{t:asym} holds without using~\eqref{f:logBM}.

\begin{remark}\label{r:classical}
If $p>1$, the exponential convergence for $\omega<p-1$ can be obtained without the logarithmic inequality. Indeed, the concavity of $\tor^{1/(n+2)}$ under Minkowski addition gives $\tor''(h_K)[\varphi,\varphi]\le0$ on $T_K$. Hence, by~\eqref{f:Lquad}, $\langle L_K\varphi,\varphi\rangle_K\le-(p-1)\|\varphi\|_K^2$, and the proof of Theorem~\ref{t:asym}(ii) applies with $p-1$ in place of $p+\gamma_K$.
\end{remark}

\appendix
\numberwithin{theorem}{section}
\renewcommand{\theHtheorem}{appendix.\Alph{section}.\arabic{theorem}}
\section{The bound for the principal radii}\label{app:radii}

In this appendix we prove Proposition~\ref{p:bounded-radii}, by adapting the regularity arguments of \cite{GH98CFflow,GH01CFflow}. In local coordinates, and after a change of time, the support function becomes a function $v$ which solves a parabolic Monge--Amp\`ere equation with H\"older continuous right-hand side. We compare $v$, in its sections of height $k_j\to0$ at a point $z_0$, with the solutions $w_j$ of the equation with constant right-hand side, which are smooth (Lemma~\ref{l:pMA}). Since the oscillation of the right-hand side in the $j$-th section is at most a power of $k_j$ (Lemma~\ref{l:sections}), the relative differences between the Hessians of $w_j$ and $w_{j+1}$ at $z_0$ are summable, and we get a bound for $D^2_yv(z_0)$ which does not depend on $z_0$. For the elliptic equation, a similar argument was used by Jian and Wang \cite{JW07}. The proof uses only the structure of the equation and some a priori bounds. We therefore carry it out for a general equation (Proposition~\ref{p:abstract}), and then apply the result to the flow~\eqref{f:flow}.

Since for $n=2$ the bound has already been observed in Section~\ref{sec:cont}, we assume that $n\ge3$. Here $m:=n-1$ (not to be confused with the exponent in Section~\ref{sec:speed}), and $u$ denotes a generic function, and not the torsion function. For $z=(y,s)\in\R^m\times\R$ we set $|z|_{\mathrm{par}}:=|y|+|s|^{1/2}$,
\[
\mathcal C_r(z_0):=\{z_0+(y,s):\ |y|<r,\ -r^2<s\le0\}\,,\qquad\mathcal C_r:=\mathcal C_r(0)\,,
\]
and, for a smooth function $u$ which is convex in $y$ and satisfies $u_s<0$,
\[
\mathcal M[u]:=-u_s\det D^2_yu\,.
\]
As in \cite{GH01CFflow}, a function is \emph{parabolically convex} if it is convex in $y$ and nonincreasing in $s$. A \emph{bowl-shaped domain} is a relatively open subset $Q$ of $\R^m\times(-\infty,0]$ whose time sections $Q(s):=\{y:\ (y,s)\in Q\}$ are convex and nondecreasing with respect to $s$; its \emph{parabolic boundary} is $\partial_{\mathrm{par}}Q:=\overline Q\setminus Q$. In particular, every $z\in Q$ is the vertex of a backward cylinder contained in $Q$. The same terminology is used after a translation in $s$. A \emph{normalized bowl-shaped domain}, with constants
$\delta_*\in(0,1)$ and $0<m_1\le m_2$, is a set $Q=\{(y,s):\ B(y,s)<0,\ s\le0\}$, where $B$ is smooth in a neighbourhood of $\overline Q$ in $\R^m\times(-\infty,0]$, parabolically convex, with $m_1\le-B_s\le m_2$, and
$B_{\delta_*}(0)\times(-\delta_*^2,0]\subset Q\subset B_1(0)\times(-1,0]$.

\begin{lemma}\label{l:pMA}\leavevmode
\begin{itemize}
\item[(i)] Let $Q$ be a bounded bowl-shaped domain, and let $u,v\in C(\overline Q)$ be parabolically convex and smooth in $Q$, with $\mathcal M[v]\ge\mathcal M[u]>0$ in $Q$.
Then $u-v\ge\min_{\partial_{\mathrm{par}}Q}(u-v)$ in $Q$.
\item[(ii)] $\mathcal M[\lambda u]=\lambda^{m+1}\mathcal M[u]$ for $\lambda>0$, $\mathcal M[u+\ell]=\mathcal M[u]$ if $\ell$ is affine in $y$ and independent of $s$, and, if
$u_r(y,s):=r^{-2}u(z_0+(ry,r^2s))$, then $\mathcal M[u_r](y,s)=\mathcal M[u](z_0+(ry,r^2s))$.
\item[(iii)] Let $Q$ be a normalized bowl-shaped domain, with constants $\delta_*$, $m_1$, $m_2$, defined by a function $B$ with $\mathcal M[B]\ge\frac12$
in $Q$. There is a unique parabolically convex $w\in C(\overline Q)\cap C^\infty(Q)$ with $\mathcal M[w]=1$ in $Q$ and $w=0$ on $\partial_{\mathrm{par}}Q$. Moreover,
$C_0^{-1}\le|\min_Qw|\le C_0$, where $C_0$ depends only on $n$ and $\delta_*$, and $-w_s$ is bounded from above in $Q$ by a constant depending only on $m_2$. For every $\vartheta\in(0,1)$, on $\{w<-\vartheta\}$ we have
$C^{-1}I\le D^2_yw\le CI$, $-w_s\ge C^{-1}$ and $|D_yw|\le C$, and, if $\mathcal C_\rho(z_0)\subset\{w<-\vartheta\}$, then
$\|w\|_{C^{2+\beta_0,1+\beta_0/2}(\mathcal C_{\rho/2}(z_0))}\le C_\rho$. Here $\beta_0\in(0,1)$ and $C$ depend only on $n$, $\delta_*$, $m_2$ and $\vartheta$, and
$C_\rho$ depends also on $\rho$.
\end{itemize}
\end{lemma}

\begin{proof}
(i) This is the comparison principle used in \cite[proof of Theorem~5.1]{GH01CFflow}. Let $Q\subset B_R(0)\times\R$ and, for $\e>0$, let $v_\e:=v+\e(|y|^2-R^2)$. Then $\mathcal M[v_\e]>\mathcal M[v]\ge\mathcal M[u]$ in $Q$, so that $u-v_\e$ has no minimum point in $Q$, and we let $\e\to0$. (ii) is elementary.

(iii) We first discuss existence, and then derive the estimates which will be needed below.

\emph{-- Existence and uniqueness.} Existence and interior smoothness follow from \cite[Lemma~3.1]{WW92CFflow}, see also problem (5.6) in \cite[proof of Theorem~5.1]{GH01CFflow}. That lemma gives a solution in $C^\infty(Q)\cap C(\overline Q)$, and hence smooth also at $s=0$, if $Q$ can be regularly approximated in the sense of \cite[Definition~3.1]{WW92CFflow}. This means that $Q$ is the limit of domains $\{B_j<0,\ s\le0\}$, where the functions $B_j$ are smooth and strictly convex in $y$, $|B_j|$ and $|D_yB_j|$ are uniformly bounded, and $-\partial_sB_j$ and $\mathcal M[B_j]$ are bounded between two positive constants. We can take $B_j=B$ for every $j$: indeed, $B$ is smooth in a neighbourhood of $\overline Q$, with $m_1\le-B_s\le m_2$ and $\mathcal M[B]\ge\frac12$, so that it is strictly convex in $y$, and $B$, $D_yB$ and $\mathcal M[B]$ are bounded in $Q$.
Uniqueness follows from (i). We recall below the estimates of \cite{GH98CFflow,GH01CFflow}, in order to keep track of the dependence of their constants on the domain $Q$.

\emph{-- Bounds for $w$ and its time derivative.} The upper bound for $|\min w|$ follows from \cite[Theorem~2.1]{GH98CFflow}. For the lower bound, as in
\cite[Lemma~2.1]{GH98CFflow}, let $b:=\e_m(|y|^2-s-\delta_*^2)$, with $2^m\e_m^{m+1}=1$, so that $\mathcal M[b]=1$; on $\partial_{\mathrm{par}}Q$ we have $|y|\ge\delta_*$ or
$s\le-\delta_*^2$, so that $b\ge0$, and (i) gives $w\le b$, whence $\min w\le b(0)=-\e_m\delta_*^2$.

Next, let $\lambda:=2^{1/(m+1)}$. Since $\mathcal M[\lambda B]\ge1=\mathcal M[w]$ and $B=w=0$ on $\partial_{\mathrm{par}}Q$, (i) gives $w\ge\lambda B$ in $Q$. For $r>0$, let
$Q_r:=\{(y,s):\ s\le0,\ B(y,s-r)<0\}$; since $B$ is nonincreasing in $s$, $Q_r\subset Q$. On $\partial_{\mathrm{par}}Q_r$ we have $w(y,s-r)=0$ and
$w(y,s)\ge\lambda B(y,s)\ge\lambda\big(B(y,s-r)-m_2r\big)=-\lambda m_2r$. Since $\mathcal M[w(\cdot,\cdot-r)]=\mathcal M[w]$ in $Q_r$, (i) gives
$w(y,s-r)-w(y,s)\le\lambda m_2r$ in $Q_r$, and, letting $r\to0$, $-w_s\le\lambda m_2\le2m_2$ in $Q$.

\emph{-- Interior estimates.} Fix $\vartheta\in(0,1)$. Since $\operatorname{diam}Q(s)\le2$ and the image of $Q$ under the parabolic normal mapping of $w$, i.e.\ under the map $(y,s)\mapsto(D_yw,\,y\cdot D_yw-w)$ (see \cite[Section~2]{GH01CFflow}), has measure at most $\int_Q\mathcal M[w]=|Q|$,
\cite[Theorem~2.1]{GH98CFflow} shows that the points of $\{w<-\vartheta/2\}$ have distance at least $c\,\vartheta^{m+1}$ from the lateral boundary of $Q$,
at the same time; since $w$ is convex in $y$ and $|w|\le C_0$, we get $|D_yw|\le C$ on $\{w<-\vartheta/2\}$. Set $v:=w+\vartheta/2$ and
$D_\vartheta:=\{w<-\vartheta/2\}$. This is a bounded bowl-shaped domain, $v=0$ on $\partial_{\mathrm{par}}D_\vartheta$, $\mathcal M[v]=1$, and its closure is a compact subset of $Q$
(relative to $s\le0$), by continuity of $w$ and its zero boundary values. The Pogorelov-type estimate \cite[Theorem~2.2]{GH98CFflow} bounds
$|v|v_{\xi\xi}$ in terms of $m$ and the bound for $|D_yv|$, for every unit vector $\xi$. Since $|v|\ge\vartheta/2$
on $\{w<-\vartheta\}$, it gives $D^2_yw\le CI$ there, as in \cite[(5.17)]{GH01CFflow}. By the equation, $-w_s=(\det D^2_yw)^{-1}\ge C^{-1}$ there, and
$\det D^2_yw=(-w_s)^{-1}\ge(2m_2)^{-1}$ gives $D^2_yw\ge C^{-1}I$. Hence on $\{w<-\vartheta\}$ the equation, written as $w_s=-(\det D^2_yw)^{-1}$, coincides with $w_s=\Gamma(D^2_yw)$, where $\Gamma$ is the concave and uniformly elliptic operator constructed in the proof of Proposition~\ref{p:radii}, with $\lambda$ and $\Lambda$ replaced by $C^{-1}$ and $C$. The interior estimates for concave uniformly parabolic equations quoted there (see also \cite[Theorem~2.3]{GH98CFflow}) give the bound on $\mathcal C_{\rho/2}(z_0)$.
\end{proof}

We now introduce the local equation and the normalized sections, adapting \cite[proof of Proposition~6.1]{GH01CFflow}. The additional ingredient for the flow is the uniform spatial separation
from the supporting affine functions, which makes the oscillation of the right-hand side small uniformly in the base point.

\emph{-- The general equation.} Let $0<S<+\infty$, and let $\bar h\in C^\infty(\sphere\times[0,S))$ be such that, for every $s\in[0,S)$, $\bar h(\cdot,s)$ is the support function of a convex domain $V_s$ with smooth boundary of positive Gauss curvature. We set $W_{\bar h}:=\nabla^2\bar h+\bar h\,I$, and we assume that there are constants $\alpha,\beta\in(0,1)$, $0<b_1\le b_2$ and $r_0,R_0,M>0$ such that:
\begin{itemize}
\item[(H1)] $V_s\subset B_{R_0}(0)$ for every $s\in[0,S)$;
\item[(H2)] $-\partial_s\bar h\,\det W_{\bar h}=\bar b$ on $\sphere\times[0,S)$, where $b_1\le-\partial_s\bar h\le b_2$, $b_1\le\bar b\le b_2$, and $|\bar b(X)-\bar b(Y)|\le M|X-Y|_{\mathrm{par}}^\alpha$ for every $X,Y\in\sphere\times[0,S)$;
\item[(H3)] $\partial V_s$ is of class $C^{1,\beta}$, uniformly in $s$: for every $s\in[0,S)$ and $q\in\partial V_s$, near $q$ the hypersurface $\partial V_s$ is the graph, over the ball $\{|z|<r_0\}$ of its tangent hyperplane at $q$ (where $z$ is centred at $q$), of a function whose modulus is at most $M|z|^{1+\beta}$.
\end{itemize}

\emph{-- Local coordinates.} Set
\[
\xi(y):=\frac{(y,-1)}{\sqrt{1+|y|^2}}\,,\qquad v(y,s):=\sqrt{1+|y|^2}\,\bar h(\xi(y),s)\qquad(y\in\R^m)\,.
\]

\emph{-- Sections.} For $z_0=(y_0,s_0)$, let $\ell_{z_0}$ be the affine function supporting $v(\cdot,s_0)$ at $y_0$, and
\[
S_k(z_0):=\{y:\ v(y,s_0)<\ell_{z_0}(y)+k\}\,,\qquad
Q_k(z_0):=\{(y,s):\ v(y,s)<\ell_{z_0}(y)+k,\ s\le s_0\}\,.
\]

\emph{-- Normalization.} By John's lemma there is an affine map $y\mapsto A_k(y-y_c)$ such that $B_{\alpha_m}(0)\subset A_k(S_k(z_0)-y_c)\subset B_1(0)$, where $\alpha_m>0$ depends only on $m$. We set
\[
\widetilde v(y',s'):=\frac{c_k}{k}\big(v(y,s)-\ell_{z_0}(y)-k\big)\,,\qquad y':=A_k(y-y_c)\,,\quad s':=\frac{s-s_0}{k}\,,
\]
with $c_k:=\big(k^m|\det A_k|^2/F(z_0)\big)^{1/(m+1)}$, where $F$ is the function in~\eqref{f:parabolic-MA} below, so that $\mathcal M[\widetilde v]$ is the function $F/F(z_0)$ written in the variables $(y',s')$. We shall also perform a translation in $y'$ and a parabolic dilation by a fixed factor $L_*$, according to Lemma~\ref{l:pMA}(ii). We denote by $T_k$ the composition of all these changes of variables, by $Q':=T_k(Q_k(z_0))$ the image of $Q_k(z_0)$, and we keep the symbol $\widetilde v$ for the transformed function, so that $\widetilde v=\frac{c_k}{kL_*^2}(v-\ell_{z_0}-k)\circ T_k^{-1}$. Finally, $\widetilde F$ is the function $F/F(z_0)$ written in the final variables.

\begin{lemma}\label{l:sections}
Let $\bar h$ satisfy (H1)--(H3), and let $s_1\in(0,S)$ and $R>0$.
\begin{itemize}
\item[(i)] The function $v$ is convex in $y$, $v_s<0$, and
\begin{equation}\label{f:parabolic-MA}
\begin{aligned}
-v_s\det D_y^2v&=F(y,s):=\bar b(\xi(y),s)\,(1+|y|^2)^{-n/2}\,,\\
D_y^2v&=\frac1{\sqrt{1+|y|^2}}E^TW_{\bar h}E\,,
\end{aligned}
\end{equation}
where $E_i=e_i-(e_i\cdot\xi)\xi$.
\item[(ii)] There are $k_0\in(0,1]$, $L_*\ge1$, $\delta_*\in(0,1)$ and $0<m_1\le m_2$ such that, for $k\le k_0$, $|y_0|\le R$ and $s_0\in[s_1,S)$, $Q'$ is a normalized bowl-shaped domain defined by $B=\widetilde v$, with constants $\delta_*$, $m_1$, $m_2$. In particular $\widetilde v=0$ on $\partial_{\mathrm{par}}Q'$, and $\mathcal M[\widetilde v]=\widetilde F$ in $Q'$.
\item[(iii)] There is $C>0$ such that, for the same $k$ and $z_0$,
\[
\|\widetilde F-1\|_{L^\infty(Q')}\le C\,k^\gamma\,,\qquad \gamma:=\frac{\alpha\beta}{1+\beta}\,,
\]
where $\alpha$ and $\beta$ are the exponents in (H2) and (H3).
\item[(iv)] For each $k\le k_0$, $c_k$, $c_k^{-1}$, $\|A_k\|$ and $\|A_k^{-1}\|$ are bounded by a constant $C_k$.
\end{itemize}
The constants in (ii)--(iv) do not depend on $z_0$. They depend only on $n$, $s_1$, $R$, the constants in (H1)--(H3) and, for $C_k$, on $k$.
\end{lemma}

\begin{proof}
We first prove~\eqref{f:parabolic-MA}.
The function $v(\cdot,s)$ is the restriction to the hyperplane $\{x_n=-1\}$ of the $1$-homogeneous extension of $\bar h(\cdot,s)$, whose Hessian at $(y,-1)$ is $(1+|y|^2)^{-1/2}W_{\bar h}(\xi)$ on $\xi^\perp$ and vanishes in the direction of $\xi$.
This gives the formula for $D^2_yv$. The matrix with entries $E_i\cdot E_j=\delta_{ij}-y_iy_j/(1+|y|^2)$ has determinant $(1+|y|^2)^{-1}$, so that $\det D^2_yv=(1+|y|^2)^{-(n+1)/2}\det W_{\bar h}$, and the first equation
in~\eqref{f:parabolic-MA} follows from $v_s=\sqrt{1+|y|^2}\,\partial_s\bar h$ and (H2).

Since $\mathcal M[\widetilde v]=c_k^{m+1}k^{-m}|\det A_k|^{-2}F$ in the variables $(y',s')$, the choice of $c_k$ gives $\mathcal M[\widetilde v]=F/F(z_0)$.

\emph{-- Size of the sections.} On $\{|y|\le R+1\}\times[0,S)$, (H2) gives positive upper and lower bounds for $F$ and $-v_s$, and
$|F(z)-F(z')|\le C|z-z'|_{\mathrm{par}}^\alpha$; in particular, $\det D_y^2v$ has positive upper and lower bounds. Moreover, $v$ is Lipschitz in $y$ there, by (H1).

Assumption (H3) implies, for $y$ sufficiently close to $y_0$,
\begin{equation}\label{f:section-separation}
v(y,s)-v(y_0,s)-D_yv(y_0,s)\cdot(y-y_0)\ge c|y-y_0|^{1+1/\beta}\,,
\end{equation}
with $c>0$ uniform in $y_0$ and $s$. To see this, write the boundary near the support point with normal $\xi(y_0)$ as a graph over its tangent plane.
The graph differs from its tangent plane by at most $M|z|^{1+\beta}$; using such points in the definition of the support function and optimizing in $z$
gives~\eqref{f:section-separation}. First choose a fixed small radius on which this estimate holds uniformly. By convexity, a section of sufficiently small
height cannot meet the boundary of this ball about $y_0$, and hence is contained in it. Applying~\eqref{f:section-separation} inside the ball gives
$\diam S_k(z_0)\le Ck^{\beta/(1+\beta)}$. Since $v$ is decreasing in $s$, $Q_k(z_0)$ lies over $S_k(z_0)$. At time $s_1/2$ the lower bound for $-v_s$ on
$[s_1/2,s_0]$ gives a gap above $\ell_{z_0}$ bounded below by a positive constant, uniformly over $S_k(z_0)$, because $s_0\ge s_1$.
Taking $k_0$ smaller, monotonicity excludes all earlier times from $Q_k(z_0)$. The same lower bound for $-v_s$ now bounds the time depth by $Ck$.
Thus, for $k\le k_0$, $Q_k(z_0)$ is contained in $\{|y|<R+1\}\times(s_1/2,S)$.

\emph{-- Volume estimate.} Since $\det D^2_yv$ is bounded between two positive constants, by the properties of the sections of convex functions we have $|S_k(z_0)|\asymp k^{m/2}$, as in \cite[proof of Proposition~6.1]{GH01CFflow} (this follows by comparing $v(\cdot,s_0)$ with quadratic functions in the normalized section), where we write $a\asymp b$ if $a/b$ is bounded from above and from below by positive constants independent of $z_0$ and $k$. Hence $|\det A_k|\asymp k^{-m/2}$ and $c_k\asymp1$.

\emph{-- Normalization.} It follows that $-\widetilde v_{s'}=c_k(-v_s)$ is bounded above and below, $\widetilde v$ is convex in $y'$, $\widetilde v=0$ on $\partial_{\mathrm{par}}Q'$, and $\mathcal M[\widetilde v]=\widetilde F$.
The minimum of $\widetilde v(\cdot,0)$, equal to $-c_k$, is attained at the image $y_0'$ of $y_0$; by convexity, $\widetilde v(\cdot,0)\le-c_k/2$ on
$y_0'+\frac12\big(A_k(S_k(z_0)-y_c)-y_0'\big)$, which contains a ball of radius $\alpha_m/2$, and the upper bound for $-\widetilde v_{s'}$ gives $\widetilde v<0$ on this
ball times $(-c,0]$. The lower bound for $-\widetilde v_{s'}$ gives $Q'\subset B_1(0)\times(-C,0]$. If $a'$ is the centre of the inner ball just obtained, choose a fixed $L_*>0$ sufficiently large and set
\[
\widehat y=(y'-a')/L_*\,,\qquad \widehat s=s'/L_*^2\,,\qquad
\widehat v(\widehat y,\widehat s)=L_*^{-2}\widetilde v(a'+L_*\widehat y,L_*^2\widehat s)\,.
\]
The transformed domain is contained in $B_1(0)\times(-1,0]$ and contains $B_{\delta_*}(0)\times(-\delta_*^2,0]$ for a uniform $\delta_*>0$. By
Lemma~\ref{l:pMA}(ii), this transformation preserves the bounds on $-\widetilde v_{s'}$ and the equation with $\widetilde F$ composed with the corresponding
change of variables. This gives (ii), with the notation introduced before the lemma.

\emph{-- Oscillation of the right-hand side.} By the bounds for the diameter and for the time depth of $Q_k(z_0)$, the oscillation of $F$ on $Q_k(z_0)$ is at most $C(k^{\alpha\beta/(1+\beta)}+k^{\alpha/2})\le Ck^\gamma$, which gives (iii). Finally, $\|A_k^{-1}\|\le\diam S_k(z_0)/\alpha_m\le C$, and $S_k(z_0)$ contains the ball of radius $k/(2L)$ about $y_0$, where
$L$ is the Lipschitz constant of $v$, so that $\|A_k\|\le2L/k$.
\end{proof}

\begin{proposition}\label{p:abstract}
Let $n\ge3$, and let $\bar h$ satisfy (H1)--(H3). Then, for every $s_1\in(0,S)$, the principal radii of $\partial V_s$ are bounded, for $s\in[s_1,S)$, by a constant which depends only on $n$, $s_1$ and the constants $\alpha$, $\beta$, $b_1$, $b_2$, $r_0$, $R_0$, $M$ in (H1)--(H3).
\end{proposition}

\begin{proof}
We use the notation of Lemma~\ref{l:sections}, with $R=1$. We fix $z_0=(y_0,s_0)$ with $|y_0|\le1$ and $s_0\in[s_1,S)$, and we denote by $C$ constants which depend only on the quantities listed in the statement, and in particular not on $z_0$ and $k$. We shall decrease $k_0$ a finite number of times, depending on the same quantities.

\emph{-- Step 1: comparison with solutions with constant right-hand side.} Let $k\le k_0$, let $Q'$, $\widetilde v$, $\widetilde F$ be as in Lemma~\ref{l:sections}, and let $\e:=\|\widetilde F-1\|_{L^\infty(Q')}\le Ck^\gamma\le\frac12$. Since $\mathcal M[\widetilde v]=\widetilde F\ge\frac12$, Lemma~\ref{l:pMA}(iii) applies in $Q'$, with $B=\widetilde v$; let $\bar w$ be the function given there. We have $(1-\e)^{m+1}\le\widetilde F\le(1+\e)^{m+1}$, and hence, by Lemma~\ref{l:pMA}(i),(ii), $(1+\e)\bar w\le\widetilde v\le(1-\e)\bar w$, as in \cite[(5.7)]{GH01CFflow}. Therefore $|\widetilde v-\bar w|\le Ck^\gamma$ in $Q'$.

The image $z_0':=T_k(z_0)$ lies on the top of $Q'$, and $\widetilde v(z_0')=\min_{Q'}\widetilde v$, since $\ell_{z_0}$ supports $v(\cdot,s_0)$ at $y_0$ and $v$ is nonincreasing in $s$. Let $\vartheta_0:=1/(2C_0)$, where $C_0$ is the constant in the bound for $\min\bar w$, so that $\min\bar w\le-2\vartheta_0$. For $k_0$ small, $\bar w(z_0')\le\min\widetilde v+Ck^\gamma\le\min\bar w+2Ck^\gamma\le-\frac32\vartheta_0$. By the bounds for $D_y\bar w$ and $\bar w_s$ on $\{\bar w<-\vartheta_0\}$ and a continuity argument, there is $\rho_1>0$, independent of $z_0$ and $k$, such that $\mathcal C_{\rho_1}(z_0')\subset\{\bar w<-\vartheta_0\}$. By Lemma~\ref{l:pMA}(iii),
\begin{equation}\label{f:wbar}
\begin{gathered}
C^{-1}I\le D^2_y\bar w\le CI\quad\text{and}\quad C^{-1}\le-\bar w_s\le C\quad\text{in }\mathcal C_{\rho_1}(z_0')\,,\\
\|\bar w\|_{C^{2+\beta_0,1+\beta_0/2}(\mathcal C_{\rho_1/2}(z_0'))}\le C\,.
\end{gathered}
\end{equation}
In the original variables, let $w_k:=\ell_{z_0}+k+\frac{kL_*^2}{c_k}\,\bar w\circ T_k$. Then $\mathcal M[w_k]=F(z_0)$ in $Q_k(z_0)$ and, since $c_k\asymp1$,
\begin{equation}\label{f:vwk}
|v-w_k|\le C\,k^{1+\gamma}\qquad\text{in }Q_k(z_0)\,.
\end{equation}

\emph{-- Step 2: comparison of two sections.} We claim that, for $k\le k_0$ and $k':=k/4$,
\begin{equation}\label{f:Hess}
D^2_yw_{k'}(z_0)\le(1+C\,k^\gamma)\,D^2_yw_k(z_0)\,.
\end{equation}
By convexity, $\frac14(S_k(z_0)-y_0)\subset S_{k'}(z_0)-y_0\subset S_k(z_0)-y_0$. Hence $A_k(S_{k'}(z_0)-y_0)$ is contained in a ball of radius $2$ and contains a ball of radius $\alpha_m/4$. Since $A_{k'}$ normalizes $S_{k'}(z_0)$, it follows that $A_{k'}A_k^{-1}$ and its inverse are bounded by a constant, and the same is true for the linear parts of $T_{k'}\circ T_k^{-1}$ and of its inverse, since the two time scales differ by the factor $4$. Moreover, $c_k\asymp1$ and $c_{k'}\asymp1$. Let $\widehat w:=\frac{c_k}{kL_*^2}(w_{k'}-\ell_{z_0}-k)\circ T_k^{-1}$, which is the function $w_{k'}$ in the variables of $Q'$. By Step~1, applied to $k'$, there is $r\in(0,\rho_1/2]$, independent of $z_0$ and $k$, such that $\widehat w$ is defined in $\mathcal C_r(z_0')$ and satisfies there the bounds in~\eqref{f:wbar}, with a larger $C$. Moreover $\mathcal M[\widehat w]=1=\mathcal M[\bar w]$ and, by~\eqref{f:vwk} for $k$ and $k'$, $|\widehat w-\bar w|\le Ck^\gamma$ in $\mathcal C_r(z_0')$. Hence $\psi:=\widehat w-\bar w$ solves $\psi_s=a^{ij}D_{ij}\psi$, where, with $\Gamma_0(N):=-(\det N)^{-1}$,
\[
a^{ij}:=\int_0^1\frac{\partial\Gamma_0}{\partial N_{ij}}\big(tD^2_y\widehat w+(1-t)D^2_y\bar w\big)\,dt\,.
\]
By~\eqref{f:wbar} this linear equation is uniformly parabolic, with coefficients bounded in $C^{\beta_0,\beta_0/2}(\mathcal C_r(z_0'))$, and the interior Schauder estimates \cite[Theorem~4.9]{Lie96} give $|D^2_y\psi(z_0')|\le Ck^\gamma$. Since $D^2_y\bar w(z_0')\ge C^{-1}I$, we get $D^2_y\widehat w(z_0')\le(1+Ck^\gamma)D^2_y\bar w(z_0')$, which is~\eqref{f:Hess} in the variables of $Q'$.

\emph{-- Step 3: conclusion.} Let $k_j:=4^{-j}k_0$. By~\eqref{f:Hess},
\[
D^2_yw_{k_j}(z_0)\le\prod_{i=0}^{j-1}(1+C\,k_i^\gamma)\,D^2_yw_{k_0}(z_0)\le C\,D^2_yw_{k_0}(z_0)\le CI\qquad\text{for every }j\,,
\]
where the last inequality follows from~\eqref{f:wbar} and Lemma~\ref{l:sections}(iv), with $k=k_0$. It remains to compare $N:=D^2_yv(z_0)$ with $D^2_yw_k(z_0)$, for some small $k=k_j$ depending on $z_0$. Since $v(\cdot,s_0)$ is smooth and $N>0$, for $k$ small $S_k(z_0)-y_0$ is contained in the ellipsoid $\mathcal E:=\{\eta\in\R^m:\ N\eta\cdot\eta<4k\}$. The set $A_k(S_k(z_0)-y_0)$ contains a ball of radius $\alpha_m$, and so does $A_k\mathcal E$, which is convex and symmetric; hence $B_{\alpha_m}(0)\subset A_k\mathcal E$, that is, $N\le4k\alpha_m^{-2}A_k^TA_k$. On the other hand, $D^2_yw_k(z_0)=\frac k{c_k}\,A_k^T\,D^2_y\bar w(z_0')\,A_k\ge C^{-1}k\,A_k^TA_k$ by~\eqref{f:wbar}. Therefore $D^2_yv(z_0)\le C\,D^2_yw_k(z_0)\le CI$.

By the relation between $D^2_yv$ and $W_{\bar h}$ in~\eqref{f:parabolic-MA}, since finitely many rotations of the chart, restricted to $|y|\le1$, cover $\sphere$, we
conclude that $W_{\bar h}\le CI$ on $\sphere\times[s_1,S)$.
\end{proof}

\begin{proof}[Proof of Proposition~\ref{p:bounded-radii}]
\emph{-- The case $T<+\infty$.} Let
\[
\bar h:=e^{-t}h\,,\qquad s:=\frac{1-e^{-(n+2)t}}{n+2}\,,\qquad S:=\frac{1-e^{-(n+2)T}}{n+2}\,,
\]
so that $V_s=e^{-t}\Omega_t$. We have $\partial_t\bar h=-e^{-t}\sigma$ and $ds/dt=e^{-(n+2)t}$, whence $-\partial_s\bar h=e^{(n+1)t}\sigma$. Since $\det W=e^{(n-1)t}\det W_{\bar h}$, \eqref{f:sigma} gives
\[
-\partial_s\bar h\,\det W_{\bar h}=\bar b:=e^{2t}\,\frac{\cF fh^p}a\,.
\]
We check the assumptions (H1)--(H3). The first one follows from Lemma~\ref{l:basic}(ii). By the same lemma and Theorem~\ref{t:speed}, $-\partial_s\bar h$ and $\bar b$ are bounded between two positive constants on $\sphere\times[0,S)$. Moreover, $a$ is H\"older continuous by Lemma~\ref{l:holder}, $h$ and $\cF$ are uniformly Lipschitz by the observation at the end of Section~\ref{sec:speed}, and $t$ is a Lipschitz function of $s\in[0,S)$, since $T<+\infty$. Hence $\bar b$ satisfies the H\"older condition in (H2). Finally, (H3) follows from Theorem~\ref{t:speed}(iii). The constants in (H1)--(H3) depend only on $n$, $p$, $f$, $T$, on the constants $\delta$, $D$ and the bounds for $\cF$ in Lemma~\ref{l:basic}(ii), and on the bounds in Theorem~\ref{t:speed} and Lemma~\ref{l:holder}.

Let $\tau\in(0,T)$. By Proposition~\ref{p:abstract}, where $s_1$ is the value of $s$ at $t=\tau$, the principal radii of $e^{-t}\Omega_t$, and hence those of $\Omega_t$, are bounded for $t\in[\tau,T)$. On $[0,\tau]$ they are bounded, since $h$ is smooth.

\emph{-- The case $T=+\infty$.} Let now $T=+\infty$. For $t_0\ge0$, the function $h(\cdot,t_0+\cdot)$ is a smooth solution on $[0,2)$ with initial body $\Omega_{t_0}$, and $\tor(\Omega_{t_0})=\tor(\Omega_0)$. The bounds in Lemma~\ref{l:basic}(ii), Theorem~\ref{t:speed} and
Lemma~\ref{l:holder} for $h$ hold for this function, with the same constants. By the dependence of the constants in (H1)--(H3) and in Proposition~\ref{p:abstract}, the previous argument with $T=2$ and $\tau=1$ bounds the principal radii on $[t_0+1,t_0+2)$ independently of $t_0$.
Since $h$ is smooth on $[0,1]$, the radii are bounded on $[0,+\infty)$.
\end{proof}

\section{The strict infinitesimal inequality}\label{app:gap}

In this appendix we prove~\eqref{f:strict}. As observed in the Introduction, knowing the equality cases in~\eqref{f:logBM} is not enough, and we use instead the fact that the logarithmic inequalities hold at all smooth bodies close to $K$. The argument consists of three steps: the strict inequality for the volume (Lemma~\ref{l:vol}), its transfer to torsion through the heat content (Lemma~\ref{l:tor}), and a compactness argument. For the volume, the infinitesimal form of the inequality and its spectral interpretation were studied by Kolesnikov and Milman \cite{KM22}. The strict inequality for the volume is known (see Remark~\ref{r:HBM}), and we include a short proof for completeness. For the torsional rigidity, the infinitesimal forms of the $L_p$ inequalities, $0\le p<1$, were studied by Hu \cite{Hu25}, who proved the strict inequality when $K$ is a ball, and deduced the $L_p$ inequalities for small smooth perturbations of the ball.

\begin{lemma}\label{l:vol}
Let $h$ be the support function of an origin-symmetric body $\Omega$ with smooth boundary of positive Gauss curvature, let $\eta\in C^\infty(\sphere)$ be even, and let $\Omega_s$ be the body with support function $h_s:=he^{s\eta}$, for $|s|$ small. If $\frac{d^2}{ds^2}\log|\Omega_s|\,\big|_{s=0}=0$, then $\eta$ is constant.
\end{lemma}

\begin{proof}
For $\psi$ even and close to $\log h$ in $C^{2}(\sphere)$, let $\mathcal L(\psi)$ be the logarithm of the volume of the body with support function $e^\psi$. Since the volume is $\frac1n\int_{\sphere}h\det(\nabla^2h+hI)$, the functional $\mathcal L$ is analytic. If $\psi_0,\psi_1$ are two such functions, $e^{(1-\lambda)\psi_0+\lambda\psi_1}$ is a support function, and hence it is the support function of the Wulff shape in the logarithmic Brunn--Minkowski inequality \cite[Theorem~1.1]{OAI26}. Thus $\mathcal L$ is concave near $\psi_\Omega:=\log h$, and $\mathcal L''(\psi)[\eta,\eta]\le0$ for every $\psi$ close to $\psi_\Omega$, with equality at $\psi_\Omega$. We deduce two facts, for every even $\xi\in C^\infty(\sphere)$. First, $\mathcal L''(\psi_\Omega)[\eta,\xi]=0$, since the form $\mathcal L''(\psi_\Omega)$ is semidefinite. Second, the function $\e\mapsto \mathcal L''(\psi_\Omega+\e\xi)[\eta,\eta]$ has a maximum at $\e=0$, and hence $\mathcal L'''(\psi_\Omega)[\eta,\eta,\xi]=0$.

Let $W_s:=\nabla^2h_s+h_sI$ and $R_s:=h_s\det W_s/|\Omega_s|$. Since $\mathcal L'(\psi_\Omega+s\eta)\xi=\int_{\sphere}R_s\,\xi$, and $R_s$ is even, the two facts give $\partial_sR_s=\partial_s^2R_s=0$ at $s=0$, at every point of $\sphere$. Hence also $\partial_s\log R_s=\partial_s^2\log R_s=0$ at $s=0$. Let $W=W_0$ and
\[
B:=W^{-1}\big(\sgrad h\otimes\sgrad\eta+\sgrad\eta\otimes\sgrad h+h\nabla^2\eta\big)\,.
\]
At $s=0$ we have $\partial_sW_s=W(\eta I+B)$ and, since $\partial_s^2h_s=h\eta^2$, also $\partial_s^2W_s=2\eta\,\partial_sW_s-\eta^2W+2h\sgrad\eta\otimes\sgrad\eta$. Therefore, at $s=0$,
\[
\partial_s\log\det W_s=(n-1)\eta+\trace B\,,\qquad
\partial_s^2\log\det W_s=2h\,w^{ij}\nabla_i\eta\nabla_j\eta-\trace(B^2)\,.
\]
Recall that $\log R_s=\log h_s+\log\det W_s-\log|\Omega_s|$. Since $\log h_s$ is affine in $s$ and $\frac{d^2}{ds^2}\log|\Omega_s|=0$ at $s=0$, we conclude that, for some constant $c$,
\[
n\eta+\trace B=c\,,\qquad \trace(B^2)=2h\,w^{ij}\nabla_i\eta\nabla_j\eta\qquad\text{on }\sphere\,.
\]
At a maximum point of $\eta$ we have $\sgrad\eta=0$, and hence $\trace(B^2)=0$. Since $W^{1/2}BW^{-1/2}$ is symmetric, it follows that $B=0$, and the first identity gives $n\max\eta=c$. In the same way, at a minimum point, $n\min\eta=c$. Hence $\eta$ is constant.
\end{proof}

\begin{remark}\label{r:HBM}
Let $\Delta_K$ be the Hilbert--Brunn--Minkowski operator, normalized as in \cite{Mil25}, so that $\Delta_K\eta=\trace B$ in the notation of the proof above, and let $\lambda_{1,e}(-\Delta_K)$ be its first nonzero even eigenvalue. Lemma~\ref{l:vol} and the logarithmic inequality \cite{OAI26} give $\lambda_{1,e}(-\Delta_K)>n$ for every smooth origin-symmetric body $K$ with positive Gauss curvature, as conjectured in \cite[Section~1.2]{Mil25}, while the non-strict inequality is equivalent to the infinitesimal form of the logarithmic inequality \cite{KM22}. That the strict inequality follows from the non-strict one for all bodies was proved by He and Liu \cite[Theorem~3]{HL25}, by an argument close to the one given above, and by Wang \cite[Theorem~1.3]{Wan25}. For unconditional bodies, the strict inequality was proved by Hu and Ivaki \cite[Theorem~1.1]{HI26}, without using \cite{OAI26}.
\end{remark}

For a bounded convex domain $\Omega$, let $v$ be the solution of $\partial_tv=\Delta v$ in $\Omega\times(0,+\infty)$, with $v=0$ on $\partial\Omega$ and $v(\cdot,0)=1$, and let $Q_\Omega(t):=\int_\Omega v(\cdot,t)$ be the heat content. Then
\begin{equation}\label{f:TQ}
\tor(\Omega)=\int_0^{+\infty}Q_\Omega(t)\,dt\,,\qquad Q_{r\Omega}(t)=r^n\,Q_\Omega(t/r^2)\,,\quad r>0\,.
\end{equation}
By \cite[formula~(3.3)]{LLS26}, which is applied to the heat content in the proof of \cite[Theorem~3.2]{LLS26}, for origin-symmetric bodies $K_0,K_1$, $\lambda\in(0,1)$ and $t_0,t_1>0$ we have
\begin{equation}\label{f:LLS}
Q_{(1-\lambda)\cdot K_0+_0\lambda\cdot K_1}\big(t_0^{1-\lambda}t_1^\lambda\big)\ge Q_{K_0}(t_0)^{1-\lambda}\,Q_{K_1}(t_1)^{\lambda}\,.
\end{equation}
By~\eqref{f:TQ}, written in the variable $\tau=\log t$, and the one-dimensional Pr\'ekopa--Leindler inequality, \eqref{f:LLS} implies~\eqref{f:logBM}.

\begin{lemma}\label{l:tor}
Let $h$, $\eta$, $\Omega_s$ be as in Lemma~\ref{l:vol}. If $\frac{d^2}{ds^2}\log\tor(\Omega_s)\,\big|_{s=0}=0$, then $\eta$ is constant.
\end{lemma}

\begin{proof}
The idea is to follow the proof by transport of the one-dimensional Pr\'ekopa--Leindler inequality, by which~\eqref{f:LLS} implies~\eqref{f:logBM}, and to keep the remainder. In Step 1 we show that the second derivative of $\log\tor(\Omega_s)$ is bounded from above by $-\int(\theta')^2e^J/\tor(\Omega)$, for a suitable function $\theta$. If it is zero, then $\theta$ is constant, and in Step 2 we deduce that, after a dilation depending on $s$, the second derivative of $\log Q_{\Omega_s}(t)$ is zero for every $t>0$. Letting $t\to0^+$, the same holds for the volume, and Lemma~\ref{l:vol} applies.

Set $J(s,\tau):=\log Q_{\Omega_s}(e^\tau)+\tau$, for $|s|$ small and $\tau\in\R$, so that $\tor(\Omega_s)=\int_\R e^{J(s,\tau)}\,d\tau$. By~\eqref{f:LLS} and~\eqref{f:logaff}, $J$ is concave in $(s,\tau)$. The regularity of $J$ and its behaviour as $\tau\to\pm\infty$, which are needed below, are discussed in Steps 3 and 4. If we add a constant to $\eta$, the bodies $\Omega_s$ are dilated by a factor which is exponential in $s$, and $\log\tor(\Omega_s)$ changes by an affine function of $s$. Hence neither the assumption nor the conclusion changes, and we may assume that $\frac{d}{ds}\tor(\Omega_s)=0$ at $s=0$.

\emph{-- Step 1: a second order inequality.} We write $J$, $J_{ss}$, $J_{\tau\tau}$, $\dots$ for the functions evaluated at $s=0$, we set $A:=J_s$, and we denote by a prime the derivative with respect to $\tau$. By our normalization
\begin{equation}\label{f:second}
\int_\R A\,e^J\,d\tau=0\,,\qquad
\tor(\Omega)\,\frac{d^2}{ds^2}\log\tor(\Omega_s)\Big|_{s=0}=\int_\R\big(J_{ss}+A^2\big)\,e^J\,d\tau\,.
\end{equation}
Let $\theta(\tau):=e^{-J(\tau)}\int_\tau^{+\infty}A\,e^{J}$, so that $(\theta e^J)'=-Ae^J$, i.e.\ $\theta'+J_\tau\theta=-A$. The function $\theta$ is the derivative at $s=0$ of the monotone maps which transport the density $e^{J(0,\cdot)}$ onto $e^{J(s,\cdot)}$, both normalized; these maps are used in the proof of the one-dimensional Pr\'ekopa--Leindler inequality. The concavity of $J$ in the direction $(1,\theta(\tau))$ gives
\begin{equation}\label{f:conc}
J_{ss}+2\theta A'+\theta^2J_{\tau\tau}\le0\qquad\text{for every }\tau\in\R\,.
\end{equation}
On the other hand, by the equation for $\theta$ and its derivative, $\theta''+J_\tau\theta'=-A'-J_{\tau\tau}\theta$, we have the identity
\begin{equation}\label{f:ident}
\big(A^2-2\theta A'-\theta^2J_{\tau\tau}\big)e^J=-(\theta')^2e^J+\big(\theta(\theta'-A)e^J\big)'\,.
\end{equation}
Let $\beta:=-(J_{ss}+2\theta A'+\theta^2J_{\tau\tau})$, which is nonnegative by~\eqref{f:conc}. By~\eqref{f:ident},
\[
(J_{ss}+A^2)\,e^J=-\big(\beta+(\theta')^2\big)e^J+\big(\theta(\theta'-A)e^J\big)'\,.
\]
The left-hand side is integrable on $\R$, by Step 3, and the function $\theta(\theta'-A)e^J$ tends to zero as $\tau\to\pm\infty$, as we shall prove in Step 4. Integrating on $[-R,R]$ and letting $R\to+\infty$, by~\eqref{f:second} we get
\[
\tor(\Omega)\,\frac{d^2}{ds^2}\log\tor(\Omega_s)\Big|_{s=0}=-\int_\R\big(\beta+(\theta')^2\big)e^J\,d\tau\,.
\]

\emph{-- Step 2: the equality case.} If the left-hand side is zero, then $\beta=0$ and $\theta'=0$ on $\R$. The first condition means that equality holds in~\eqref{f:conc} for every $\tau$, and by the second one $\theta$ is equal to a constant $c$. Hence $J_{ss}+2cJ_{s\tau}+c^2J_{\tau\tau}=0$, that is, the second derivative at $s=0$ of $s\mapsto J(s,\tau+cs)$ is zero for every $\tau$. Let $\widetilde\Omega_s:=e^{-cs/2}\,\Omega_s$, whose support function is $he^{s\widetilde\eta}$, with $\widetilde\eta:=\eta-c/2$. By~\eqref{f:TQ}, with $\tau=\log t$,
\[
\log Q_{\widetilde\Omega_s}(t)=-\frac{ncs}2+\log Q_{\Omega_s}(e^{cs}t)=J(s,\tau+cs)-\tau-\frac{(n+2)\,cs}2\,.
\]
The last two terms are affine in $s$, and hence
\[
\frac{d^2}{ds^2}\log Q_{\widetilde\Omega_s}(t)\Big|_{s=0}=0\qquad\text{for every }t>0\,.
\]
Letting $t\to0^+$, by Step 3 we get $\frac{d^2}{ds^2}\log|\widetilde\Omega_s|\,\big|_{s=0}=0$. By Lemma~\ref{l:vol}, $\widetilde\eta$ is constant, and so is $\eta$.

\emph{-- Step 3: regularity in $s$, and the limit $t\to0^+$.} Let $\Phi_s:\overline\Omega\to\overline{\Omega_s}$ be diffeomorphisms depending smoothly on $s$, with $\Phi_0=\mathrm{id}$, let $v_s$ be the solution of the heat equation in $\Omega_s$ considered above, and let $V:=v_s\circ\Phi_s$. Then $V=0$ on $\partial\Omega$, $V(\cdot,0)=1$, and
\[
m_s\,\partial_tV=\operatorname{div}(N_s\nabla V)\,,\qquad Q_{\Omega_s}(t)=\int_\Omega m_s\,V(\cdot,t)\,,
\]
where $m_s:=\det\nabla\Phi_s$ and the matrices $N_s$ are smooth in $s$, and uniformly positive. We set $L_s:=-\operatorname{div}(N_s\nabla\,\cdot\,):H^1_0(\Omega)\to H^{-1}(\Omega)$ and $\mathcal R_s(\lambda):=(\lambda m_s+L_s)^{-1}$. For a sufficiently small $\mu>0$, let $\Sigma$ be the set of the $\lambda\in\mathbb C$ with $|\arg\lambda|\le\frac34\pi$ or $|\lambda|\le\mu$. Testing the equation $\lambda m_sz+L_sz=g$ with $\bar z$, and using the Poincar\'e inequality, we see that $\mathcal R_s(\lambda)$ exists for $\lambda\in\Sigma$, that it is bounded from $H^{-1}$ to $H^1_0$, and that its norm is at most $C(1+|\lambda|)^{-1/2}$ from $L^2$ to $H^1_0$ and from $H^{-1}$ to $L^2$, and at most $C(1+|\lambda|)^{-1}$ from $L^2$ to $L^2$. Denoting by a dot the derivative with respect to $s$, we have $\dot{\mathcal R}_s(\lambda)=-\mathcal R_s(\lambda)\,(\lambda\dot m_s+\dot L_s)\,\mathcal R_s(\lambda)$. By these estimates, and by differentiating this identity once more, we get
\[
\|\partial_s^j\mathcal R_s(\lambda)\|_{L^2\to L^2}\le\frac{C}{1+|\lambda|}\qquad\text{for }\lambda\in\Sigma\,,\quad j=0,1,2\,.
\]
For $g\in L^2(\Omega)$, the solution with initial datum $g$ is $V(\cdot,t)=\frac1{2\pi i}\int e^{\lambda t}\mathcal R_s(\lambda)(m_sg)\,d\lambda$, where the integral is on the boundary of $\Sigma$. For $t\le1$ we can replace this path by the boundary of $\{\lambda:\ |\arg\lambda|\le\frac34\pi,\ |\lambda|\ge1/t\}$, which is contained in $\Sigma$. On the boundary of $\Sigma$ we have $\operatorname{Re}\lambda\le-\mu/\sqrt2$, which gives the exponential decay for $t\ge1$. On the second path, $|e^{\lambda t}|\le e$ on the arc, whose length is at most $C/t$, while on the two half-lines the integral of $|e^{\lambda t}|/|\lambda|$ is bounded independently of $t$. Therefore, for $t>0$, $V$ is a smooth function of $(s,t)$ with values in $L^2(\Omega)$, and
\begin{equation}\label{f:energy}
\|\partial_s^jV(\cdot,t)\|_{L^2}\le C\,e^{-ct}\,\|g\|_{L^2}\qquad\text{for }t>0\,,\quad j=0,1,2\,,
\end{equation}
with $c,C>0$ locally independent of $s$. If $g\in C^\infty_c(\Omega)$, then $-\partial_tV$ is the solution with initial datum $m_s^{-1}L_sg$, which is smooth in $s$, so that $\|\partial_s^j(V(\cdot,t)-g)\|_{L^2}\le C_gt$. By~\eqref{f:energy} and by density, for $g=1$ we have $V(\cdot,t)\to1$ and $\partial_s^jV(\cdot,t)\to0$ in $L^2(\Omega)$ as $t\to0^+$, for $j=1,2$. It follows that $J$ is smooth, that we can differentiate twice under the integral sign in~\eqref{f:TQ}, and that $\partial_s^jQ_{\Omega_s}(t)\to\int_\Omega\partial_s^jm_s=\partial_s^j|\Omega_s|$ as $t\to0^+$, for $j=0,1,2$.

\emph{-- Step 4: behaviour as $\tau\to\pm\infty$.} Let $M:=\max|\eta|$. Since $e^{-|s|M}\Omega\subset\Omega_s\subset e^{|s|M}\Omega$, and the heat content is monotone with respect to inclusion, by~\eqref{f:TQ} $\log Q_{\Omega_s}(t)$ lies between the values of $\log Q_\Omega(e^{\pm2sM}t)\mp nsM$. Differentiating at $s=0$, since $J_\tau=1+t\,Q_\Omega'(t)/Q_\Omega(t)\le1$, with $t=e^\tau$, we get
\begin{equation}\label{f:A}
|A|\le M\,(n+2-2J_\tau)\,.
\end{equation}
The function $J$ is concave in $\tau$. As $\tau\to-\infty$ we have $J-\tau\to\log|\Omega|$, and hence $J_\tau\to1$. As $\tau\to+\infty$, by the spectral representation $-Q_\Omega'/Q_\Omega$ tends to a positive constant, and hence $J_\tau\to-\infty$, with $|J_\tau|\le Ce^\tau$. If $J_\tau\le-1$ on $[\tau,+\infty)$, by~\eqref{f:A}
\[
|\theta|\le M\,e^{-J}\int_\tau^{+\infty}(n+2-2J_\tau)\,e^J=M\Big((n+2)\,e^{-J}\int_\tau^{+\infty}e^J+2\Big)\le M(n+4)\,.
\]
By the first equality in~\eqref{f:second} we have also $\theta=-e^{-J}\int_{-\infty}^\tau Ae^J$, so that in the same way $|\theta|\le2M(n+2)$ if $J_\tau\ge\frac12$ on $(-\infty,\tau]$. Thus $\theta$ is bounded and, since $\theta'-A=-2A-J_\tau\theta$, we have $|\theta(\theta'-A)|e^J\le C(1+|J_\tau|)\,e^J\to0$ as $\tau\to\pm\infty$.
\end{proof}

\begin{proof}[Proof of~\eqref{f:strict}]
For $\varphi\in T_K$ let $\mathcal Q(\varphi):=-\langle L_K\varphi,\varphi\rangle_K-p\,\|\varphi\|_K^2$. By~\eqref{f:Lquad}, polarized, $\langle L_K\varphi,\zeta\rangle_K$ is symmetric in $\varphi,\zeta\in T_K$, because so is $\tor''(h_K)[\varphi,\zeta]$, and $\mathcal Q$ is nonnegative by the first part of Lemma~\ref{l:gap}. By~\eqref{f:garding}, $\mathcal Q(\varphi)\ge c\,\|\varphi\|_{H^1}^2-C\|\varphi\|_K^2$; moreover, $\mathcal Q$ extends by continuity to $H^1(\sphere)$.

Assume by contradiction that~\eqref{f:strict} is false for every $\gamma_K>0$. Then there are $\varphi_j\in T_K$ with $\|\varphi_j\|_K=1$ and $\mathcal Q(\varphi_j)\to0$. This sequence is bounded in $H^1(\sphere)$, and a subsequence converges weakly in $H^1$ and strongly in $L^2$ to an even function $\varphi$ with $\int_{\sphere}\rho_K\varphi=0$, $\|\varphi\|_K=1$ and, by lower semicontinuity, $\mathcal Q(\varphi)=0$. Since $\mathcal Q\ge0$, its bilinear form vanishes at $(\varphi,\zeta)$ for every admissible $\zeta$, i.e.\ $\varphi$ is a weak solution of $L_K\varphi+p\varphi=\mu h_K$ for some $\mu\in\R$. Since $L_K$ is the sum of an elliptic operator of order two with smooth coefficients and of an operator of order one, $\varphi$ is smooth.

Let $\eta:=\varphi/h_K$, and let $\Omega_s$ be the body with support function $h_Ke^{s\eta}$. By the computation in the proof of Lemma~\ref{l:gap}, at $s=0$ the second derivative of $\log\tor(\Omega_s)$ is a multiple of $\mathcal Q(\varphi)$, and hence it is zero. By Lemma~\ref{l:tor}, $\varphi=ch_K$ for some $c\in\R$, and $0=\int_{\sphere}\rho_K\varphi=c\,(n+2)\tor(K)$ gives $c=0$, in contradiction with $\|\varphi\|_K=1$.
\end{proof}

\section*{Acknowledgements}
The authors wish to thank Carlo Sinestrari for the interesting conversations on these topics.

\section*{Conflict of interest and data availability}
The authors declare that they have no conflict of interest. No datasets were generated or analyzed during the current study.

\section*{Use of AI tools}
During the preparation of this work the authors used Claude (Anthropic) and ChatGPT (OpenAI) to assist with the editing of the text, the search and check of the literature, and the verification of some of the proofs. The authors take full responsibility for the content of the publication.

\end{document}